\documentclass[11pt]{article}
\usepackage[letterpaper,margin=1in]{geometry}
\usepackage{amsmath,amssymb,amsthm,mathtools}
\usepackage[T1]{fontenc}
\usepackage{lmodern,microtype}
\usepackage[hidelinks]{hyperref}
\usepackage{fancyhdr}
\newtheorem{theorem}{Theorem}\newtheorem{lemma}{Lemma}\newtheorem{corollary}{Corollary}\theoremstyle{remark}\newtheorem{remark}{Remark}
\newcommand{\R}{\mathbb R}\newcommand{\grad}{\nabla}\newcommand{\norm}[1]{\left\|#1\right\|}\newcommand{\ip}[2]{\left\langle #1,#2\right\rangle}
\allowdisplaybreaks[2]
\title{\bfseries Existence of Nontrivial Weakly Localized Asymptotic States for Focusing NLS}
\author{Avy Soffer\\
\small Department of Mathematics, Rutgers University\\
\small \href{mailto:soffer@math.rutgers.edu}{\texttt{soffer@math.rutgers.edu}}}
\hypersetup{pdftitle={Existence of Nontrivial Weakly Localized Asymptotic States for Focusing NLS},
 pdfauthor={Avy Soffer},
 pdfkeywords={Nonlinear Schrödinger equations, mass-critical nonlinearity, saturation, weak localization, sub-ballistic spreading, scattering theory, asymptotic completeness}}
\date{December 17, 2026}
\begin{document}
\maketitle\thispagestyle{plain}
\begin{abstract}
We consider a focusing nonlinear Schr\"odinger equation whose nonlinearity is mass-critical at low amplitude, with a focusing higher-order correction, and saturates at high amplitude. In dimensions $d\ge3$, and separately in dimension two, we construct a global radial $H^1$ solution with the mass of the critical ground state and zero energy that neither scatters nor remains spatially localized as $t\to-\infty$. Along a sequence of times it converges, after rescaling, to the ground state, with scales bounded above and below by powers of $|t|$ with exponents in $(0,1)$. Its free scattering component vanishes, so its entire mass is carried by a sub-ballistic state that spreads along this sequence; under asymptotic completeness it spreads for all large negative times. In two dimensions we also prove that every radial $H^1$ solution decomposes into a free wave and a sub-ballistic remainder.
\end{abstract}



\section{Introduction-Equation and main result}
The analysis of dispersive and hyperbolic equations relies in large part on understanding the large time behavior of the solutions.
A key step is finding all possible asymptotic states of the system, the problem of Asymptotic Completeness (AC).

Based on special cases and numerical evidence, we have a fairly good conjecture for such equations: Either the solution blows up in a finite time (with some computable profile),
or it breaks to a sum of localized solutions in space and a free wave (radiation), that move freely and independently \cite{tao2004asymptotic,soffer2007soliton}.
There are known exceptions to this picture, but they are non-generic: unstable breathers, trains of solitons with same velocity etc...

In the last few years, a general scattering theory was developed for a general class of interactions, including nonlinear and time dependent potentials \cite{SofferWu2026,mavrogiannis2025decomposition,liu2025large,liu2020general,soffer2022large}; see the review \cite{Soffer2024}.
See also the previous work of Tao on NLS \cite{tao2008global}, and the series of works on the energy critical wave equations \cite{collot2026non} and cited references.

A quick summary of the latest results says that all solutions are a combination of free waves, localized (but maybe time dependent) solutions in space AND non-radiative, self-similar solutions that spread sub-ballistically.
In the paper \cite{SofferWu2023Radial} it was shown, for radial data and solutions bounded in $H^1$ uniformly in time, that for sufficiently localized interactions in space (dimension 5 or more) there are no spreading solutions. In one dimension, for a localized potential and a defocusing nonlinearity, Soffer and Stewart \cite{SofferStewart2025} prove that solutions decompose into a free wave and a weakly localized part whose $L^2$ norm is concentrated in $|x|\le t^{1/2+}$.

However, when the interaction does not decay fast enough, there are spreading solutions. In \cite{SofferWu2022SS}
it is shown that for interactions that decay like $|x|^{-2}$ in three or more dimensions, there are linear potentials, time dependent, for which global, stable, smooth solutions exist that spread at any rate $t^{\alpha}, 0<\alpha <1/2.$ These solutions are stable under small nonlinear perturbations, and any localized linear potential. They are present when other parts of the solutions are localized and free waves are present.
They have nonzero $L^2$ norm, and are therefore physically relevant.
Further results show that in the long range scattering on time dependent potentials, the weakly localized states can spread faster than $t^{1/2}$ \cite{SofferStewartWu2026}.
Whether such solutions exist for a purely nonlinear equation was left open in \cite{SofferWu2022SS}. In the present work we construct a spreading solution of an autonomous, purely nonlinear equation, with no potential. It is global, its entire mass spreads along a sequence of times, and it has the mass of the critical ground state and zero energy. We do not prove that it is self-similar for all times. The construction is stable under changes of the nonlinearity (Remark~\ref{rem:nonlin}). The proofs concerning genericity with respect to the initial data, and the effect of an additional localized potential, are postponed to later work; what we expect is described in Sections~\ref{sec:expect} and~\ref{sec:expect2d}.

The nonlinearity is mass-critical to leading order at low amplitude, has a focusing higher-order correction, and is bounded at high amplitude. A time-translation compactness construction and a localized dilation inequality yield vanishing kinetic energy along a sequence of negative times and convergence to the critical elliptic ground state after rescaling. A mass-flux estimate then shows that the solution stays in a region $|x|\le|t|^\gamma$ with $\gamma<1$, and that its free component vanishes, so that the non-free state carries the entire mass. No asymptotic completeness theorem is assumed for this. Asymptotic completeness is used only in Corollary~\ref{cor:ac}, to pass from a sequence of times to all times. The result does not require a unique power-law scaling or the stability of a prescribed self-similar solution. Quantitative intermediate-scale bounds and a formal prediction of a sharper rate are also discussed. In two dimensions we prove existence of the free scattering channel by a fixed-positive-energy Cook estimate, establish mass and energy decoupling, and apply this to the constructed trajectory. A separate exterior radial momentum argument excludes non-free ballistic spreading for arbitrary radial $H^1$ solutions in dimension two. It is adapted from Soffer--Stewart--Wu \cite{SofferStewartWu2026}, which to our knowledge is the only work containing the argument for the region $|x|>ct$, $c>0$.

\paragraph{Terminology.} By \emph{weakly localized} we mean spreading but not free. Precisely, $W(t)$ is weakly localized as $t\to-\infty$ if
\begin{equation}\label{defwl}
 \lim_{t\to-\infty}\int_{|x|\le R}|W(t,x)|^2\,dx=0\ \ \text{for every }R,
 \quad
 \lim_{t\to-\infty}\int_{|x|>|t|^{\gamma}}|W(t,x)|^2\,dx=0\ \ \text{for some }\gamma<1.
\end{equation}
The first condition excludes solitons and bound states, and the second excludes free waves. If the second condition holds and the first holds along a sequence $t_n\to-\infty$, we say that $W$ is weakly localized \emph{along} $t_n$. We call $W$ \emph{sub-ballistic} if $\int_{|x|>\eta|t|}|W(t,x)|^2\,dx\to0$ for every $\eta>0$, and \emph{uniformly spatially tight} if $\sup_t\int_{|x|>R}|W(t,x)|^2\,dx\to0$ as $R\to\infty$.

Let $d\ge3$, $c,\varepsilon>0$, and choose
\begin{equation}\label{range}
0<\sigma<\frac{4}{d(d-2)}.
\end{equation}
Consider the autonomous equation
\begin{equation}\label{nls}
i\partial_t u=-\Delta u-g(|u|^2)u,\qquad
 g(\rho)=\frac{\rho^{2/d}+c\rho^{2/d+\sigma}}
 {1+\varepsilon\rho^{2/d+\sigma}}.
\end{equation}
Write $G(\rho)=\int_0^\rho g(s)\,ds$. The conserved mass and energy are
\begin{equation}\label{energy}
M(u)=\norm{u}_2^2,\qquad E(u)=\tfrac12\norm{\grad u}_2^2-\tfrac12\int_{\R^d}G(|u|^2)\,dx.
\end{equation}
Let $Q$ be the positive radial ground state of
\begin{equation}\label{Q}
-\Delta Q+Q-Q^{1+4/d}=0,\qquad M_c=\norm{Q}_2^2.
\end{equation}
We use the standard sharp Gagliardo--Nirenberg inequality and its ground-state equality characterization \cite{Weinstein1983,Kwong1989}. Put
\[
p_c=2+4/d,\quad p_1=2+4/d+2\sigma,\quad q=2+d\sigma,
\qquad E_0(u)=\tfrac12\norm{\grad u}_2^2-\tfrac1{p_c}\norm{u}_{p_c}^{p_c}.
\]
The restriction \eqref{range} is precisely $p_1<2d/(d-2)$.

\begin{theorem}[Existence and subsequential spreading]\label{main}
There is $k_0>0$ such that for every $\kappa\in(0,k_0)$ equation \eqref{nls} has a nonzero radial global $H^1$ solution $U=U_\kappa$ with
\begin{equation}\label{ME} M(U)=M_c,\qquad E(U)=0,\end{equation}
and
\begin{equation}\label{kappa} \sup_{t\le0}\norm{\grad U(t)}_2=\norm{\grad U(0)}_2=\kappa.\end{equation}
It satisfies
\begin{equation}\label{avg}
\lim_{T\to\infty}\frac1T\int_{-T}^0\norm{\grad U(t)}_2^q\,dt=0.
\end{equation}
In particular, there are $t_n\to-\infty$, $\lambda_n\to\infty$ and phases $\gamma_n$ such that
\begin{equation}\label{profile}
\lambda_n^{d/2}e^{-i\gamma_n}U(t_n,\lambda_n y)\longrightarrow Q(y)
\quad\text{strongly in }H^1(\R^d).
\end{equation}
The scales can be chosen to satisfy, with constants independent of $n$,
\begin{equation}\label{bounds}
 |t_n|^{a_*}\lesssim\lambda_n\lesssim |t_n|^{b_*},\qquad
 a_*=\frac{2(d-1)}{(3d-2)(2+d\sigma)},\qquad b_*=\frac{2d-1}{3d-2}.
\end{equation}
\end{theorem}
Note that $0<a_*<b_*<1$. The function $\overline{U(-t)}$ also solves \eqref{nls}, so the same statements hold with $-\infty$ replaced by $+\infty$.

\begin{theorem}[Identification of the asymptotic state]\label{ac}
Let $U$ be a solution given by Theorem~\ref{main}. Then, as $t\to-\infty$:
\begin{enumerate}
 \item $U$ is weakly localized along the sequence $t_n$ of Theorem~\ref{main}. The exterior condition holds for all times: for every $b_*<\gamma<1$,
 \begin{equation}\label{wlhigh}
 \lim_{t\to-\infty}\int_{|x|>|t|^\gamma}|U(t,x)|^2\,dx=0.
 \end{equation}
 \item $e^{-it\Delta}U(t)\rightharpoonup0$ in $H^1$. Consequently, if
 \begin{equation}\label{decomp}
 U(t)=e^{it\Delta}f+W(t)+o_{L^2}(1),\qquad
 e^{-it\Delta}W(t)\rightharpoonup0\quad\text{in }L^2,
 \end{equation}
 then $f=0$ and $\norm{U(t)-W(t)}_2\to0$. Thus $U$ is its own non-free asymptotic state, with mass $M_c$ and energy zero.
 \item $U$ is not uniformly spatially tight. More generally, $U$ cannot be written as $e^{it\Delta}f+L(t)+o_{L^2}(1)$ with $L$ uniformly spatially tight.
\end{enumerate}
\end{theorem}
No asymptotic completeness theorem is used in these two results. Theorem~\ref{ac} leaves open whether $U$ may refocus for short times between the times $t_n$. Asymptotic completeness excludes this.

\begin{corollary}[Spreading at all times under asymptotic completeness]\label{cor:ac}
Let $U$ be a solution given by Theorem~\ref{main}. Suppose that, as $t\to-\infty$,
\begin{equation}\label{acsplit}
 U(t)=e^{it\Delta}f+L(t)+W(t)+o_{L^2}(1),
\end{equation}
where $L$ is uniformly spatially tight, $\norm{L(t)}_2$ converges, and $W$ is weakly localized in the sense of \eqref{defwl}. Then $f=0$, $\norm{L(t)}_2\to0$, and $U$ is weakly localized for all times. Moreover $\norm{\grad U(t)}_2\to0$ as $t\to-\infty$, and \eqref{profile} holds along every sequence $t_n\to-\infty$, with $\lambda_n=\norm{\grad Q}_2/\norm{\grad U(t_n)}_2$ and suitable phases.
\end{corollary}
In other words, if there is no free wave and no soliton along one sequence of times, there is none at any time.

The free-plus-weakly-localized decomposition is motivated by the general-data scattering framework of Soffer and Wu \cite{SofferWu2026} and the review \cite{Soffer2024}. Related existence constructions and radial resolution results appear in \cite{SofferWu2022SS,SofferWu2023Radial}; the latter addresses higher dimensions under spatial localization hypotheses.

\section{Small-gradient estimates and the dilation sign}
The low-density expansion is
\begin{align}
 g(\rho)&=\rho^{2/d}+c\rho^{2/d+\sigma}+o(\rho^{2/d+\sigma}),\label{gexp}\\
 G(\rho)&=\frac{\rho^{1+2/d}}{1+2/d}
 +\frac{c\rho^{1+2/d+\sigma}}{1+2/d+\sigma}+o(\rho^{1+2/d+\sigma}).\label{Gexp}
\end{align}
Also $g$ and $\rho g'(\rho)$ are bounded, so $z\mapsto g(|z|^2)z$ is globally Lipschitz on $\mathbb C$. The standard semilinear Schr\"odinger Cauchy theory \cite{Cazenave2003,Tao2006} gives a unique global $H^1$ flow, preserving mass, energy and radial symmetry. For clarity, the global $L^2$ flow follows by the Duhamel contraction on short intervals, and boundedness of the derivative of the nonlinearity gives the $H^1$ persistence estimate $\norm{\grad u(t)}_2\le e^{C|t-s|}\norm{\grad u(s)}_2$. Conservation follows by regularization. In particular, $\norm{\grad u(t)}_2^2\le 2E(u)+\norm{g}_\infty M(u)$. Finite variance persists on finite intervals for data in $H^1\cap L^2(|x|^2dx)$ by the mass flux identity.

Let $A=(x\cdot p+p\cdot x)/2$, $p=-i\grad$, and set
\begin{equation}\label{D}
 \mathcal D(\rho)=(d+2)G(\rho)-d\rho g(\rho).
\end{equation}
For finite-variance solutions the dilation and variance identities are
\begin{equation}\label{virial}
\frac{d}{dt}\ip{u}{Au}=4E(u)+\int \mathcal D(|u|^2)\,dx,
\qquad \frac{d}{dt}\int |x|^2|u|^2\,dx=4\ip{u}{Au}.
\end{equation}
The sign of the first correction is decisive:
\begin{equation}\label{Dexp}
 \mathcal D(\rho)=-\frac{dc\sigma}{1+2/d+\sigma}\rho^{1+2/d+\sigma}
 +o(\rho^{1+2/d+\sigma}).
\end{equation}
For all $\rho\ge0$, the absolute values of $\mathcal D(\rho)$ and $G(\rho)-\rho^{1+2/d}/(1+2/d)$ are bounded by $C\rho^{1+2/d+\sigma}$: this follows from the expansions near zero and boundedness of $g$ at infinity. Similarly $|G(\rho)|+|\rho g(\rho)|\le C\rho^{1+2/d}$ globally.

\begin{lemma}[Negative dilation at small kinetic norm]\label{sign}
There are $k_0,c_0>0$ such that every nonzero radial $u\in H^1$ satisfying $M(u)\le M_c$, $E(u)\le0$, and $k=\norm{\grad u}_2\le k_0$ obeys
\begin{equation}\label{neg}
\int \mathcal D(|u|^2)\,dx\le-c_0 k^q.
\end{equation}
\end{lemma}
\begin{proof}
The sharp inequality states
\begin{equation}\label{GN}
\tfrac1{p_c}\norm{v}_{p_c}^{p_c}\le\tfrac12
\left(\frac{M(v)}{M_c}\right)^{2/d}\norm{\grad v}_2^2.
\end{equation}
By the global remainder bound above and Gagliardo--Nirenberg interpolation,
\begin{equation}\label{remainder}
|E(u)-E_0(u)|\le C\norm{u}_{p_1}^{p_1}\le C k^q,
\end{equation}
for bounded mass. Rescale $v(y)=k^{-d/2}u(y/k)$, so $\norm{\grad v}_2=1$ and $M(v)\le M_c$. Then $0\le E_0(v)\le Ck^{d\sigma}$.

For any sequence $k\to0$, the corresponding $v$ are bounded in radial $H^1$. Along a subsequence they converge weakly in $H^1$ and strongly in $L^{p_c}\cap L^{p_1}$ by compact radial embedding \cite{Strauss1977,Lions1982}. The limiting $L^{p_c}$ norm saturates \eqref{GN} with gradient bound one and mass bound $M_c$. Equality forces the limit to have exactly those two norms. Thus convergence is strong in $H^1$, and the limit is $e^{i\theta}Q_*$, where $Q_*$ is a fixed mass-preserving dilation of $Q$ normalized to have gradient norm one. The equality characterization is the only ground-state rigidity used here.

By \eqref{Dexp}, the global bound on $\mathcal D$, and strong $L^{p_1}$ convergence,
\[
 k^{-q}\int \mathcal D(|u|^2)\,dx
 =\int k^{-d-q}\mathcal D(k^d|v|^2)\,dy
 \longrightarrow-\frac{dc\sigma}{1+2/d+\sigma}\norm{Q_*}_{p_1}^{p_1}<0.
\]
The limit follows, for example, from uniform integrability of $|v|^{p_1}$ and the pointwise low-density expansion along an almost everywhere convergent subsequence. Since the limit is independent of phase, a contradiction sequence proves \eqref{neg} uniformly for all sufficiently small $k$.
\end{proof}

\section{Construction by first-exit time translation}
Let $k_0$ be as in Lemma~\ref{sign}. Choose $0<\kappa<k_0$ and $L_n\to\infty$ with $L_n>\norm{\grad Q}_2/\kappa$, so that $\norm{\grad u_n(0)}_2<\kappa$ below. Let $u_n$ be the solution with initial data $L_n^{-d/2}Q(x/L_n)$ at time zero. These data are real, radial and have finite variance. Their mass is $M_c$ and, by \eqref{Gexp} and $E_0(Q)=0$,
\begin{equation}\label{initialE}
E_n:=E(u_n)=-\frac{c}{p_1}L_n^{-q}\norm{Q}_{p_1}^{p_1}+o(L_n^{-q})<0
\end{equation}
for sufficiently large $n$. Define the first positive time $T_n$ when $\norm{\grad u_n(T_n)}_2=\kappa$.

This time is finite: otherwise Lemma~\ref{sign} and \eqref{virial} give $\frac{d}{dt}\ip{u_n}{Au_n}\le4E_n<0$ for all positive times. The initial dilation is zero, so the variance would satisfy $V_n(t)\le V_n(0)+8E_nt^2$, contradicting nonnegativity. The gradient persistence estimate implies $T_n\to\infty$, because $\norm{\grad u_n(0)}_2\to0$.

Translate time to the first exit:
\begin{equation}\label{translate}
 U_n(t)=u_n(T_n+t),\qquad -T_n\le t\le0.
\end{equation}
Then $\norm{\grad U_n(0)}_2=\kappa$ and $\norm{\grad U_n(t)}_2\le\kappa$ throughout this interval. The sequence has mass $M_c$ and energy $E_n\to0$.

\paragraph{Passage to a solution.} On each compact negative-time interval, the sequence is uniformly bounded in $H^1$, and its time derivative is bounded in $H^{-1}$ by the equation and the bounded potential. Local compactness and interpolation give, after diagonal extraction, convergence in $C_t L^2_{\mathrm{loc}}$ and weak $H^1$ convergence at each fixed time. The latter assertion follows from uniform $H^1$ bounds and the identified local $L^2$ limit. Radial compact embedding upgrades this to strong $L^r$ convergence at every fixed time for $2<r<2d/(d-2)$. Passing to the distributional equation uses local strong $L^2$ convergence and global Lipschitz continuity of the nonlinearity. The limit is the unique global $H^1$ solution with its trace at zero: the bounded $L^2$ distributional solution satisfies Duhamel's formula and $L^2$ uniqueness, and its trace belongs to $H^1$. Hence mass and energy are conserved. By lower semicontinuity and strong $L^{p_c}$ convergence,
\begin{equation}\label{limbounds}
 M(U)\le M_c,\quad E(U)\le0,\quad \sup_{t\le0}\norm{\grad U(t)}_2\le\kappa.
\end{equation}
Here the potential integrals converge because $|g(\rho)|\lesssim\rho^{2/d}$, implying continuity of $u\mapsto\int G(|u|^2)$ in $L^{p_c}$.

\paragraph{Nonzero limit.} At the exit time the energy identity yields
\[
\int G(|U_n(0)|^2)\,dx=\kappa^2-2E_n\longrightarrow\kappa^2.
\]
Strong $L^{p_c}$ convergence yields the same integral for $U(0)$; in particular $U(0)\ne0$. This is why it is important to translate at a fixed, nonzero kinetic threshold rather than take the limit of the broad data directly.

\section{Localized dilation and time-averaged spreading}
The limit need not have finite variance. Let $F$ be a smooth radial cutoff, equal to one on $[0,1]$, zero on $[2,\infty)$, with $0\le F\le1$ and $F'\le0$. Set $g_R(x)=xF(|x|/R)$ and
\[
 A_R=\tfrac12(g_R\cdot p+p\cdot g_R),\qquad a_R(t)=\ip{U(t)}{A_R U(t)}.
\]
The localized identity, interpreted in the integrated sense for $H^1$ solutions, is
\begin{align}
 a_R'(t)={}&2\sum_{j,k}\int \partial_jg_{R,k}\,\operatorname{Re}(\partial_j\bar U\,\partial_k U)\,dx\nonumber\\
 &-\tfrac12\int\Delta\operatorname{div}g_R\,|U|^2\,dx\nonumber\\
 &-\int\operatorname{div}g_R\bigl(|U|^2g(|U|^2)-G(|U|^2)\bigr)\,dx.\label{localvir}
\end{align}
This follows from the commutator with $p^2$ and the chain rule for the nonlinear pressure; the formula extends by approximation. For classical localized virial methods in radial NLS, see \cite{OgawaTsutsumi1991,Cazenave2003}. The kinetic term is exactly
\begin{equation}\label{boundary}
2\int F(r/R)|\grad U|^2\,dx+2\int (r/R)F'(r/R)|\partial_r U|^2\,dx.
\end{equation}
The second term is nonpositive and supported at the boundary. Thus the kinetic term is bounded above by $2\norm{\grad U}_2^2$. The higher-order linear term is $O(R^{-2}M(U))$. The nonlinear term differs from its full dilation counterpart by at most $C\int_{r>R}|U|^{p_c}$. For radial $H^1$ functions the radial Sobolev estimate yields
\[
 |U(r)|\lesssim r^{-(d-1)/2}\norm{U}_2^{1/2}\norm{\grad U}_2^{1/2},
 \qquad \int_{r>R}|U|^{p_c}\lesssim R^{-\beta},\quad \beta=\frac{2(d-1)}d.
\]
All constants are uniform in negative time by \eqref{limbounds}. Combining \eqref{localvir}, \eqref{neg} and $E(U)\le0$, we obtain for $R\ge1$
\begin{equation}\label{localineq}
 a_R'(t)\le-c_0\norm{\grad U(t)}_2^q+CR^{-\beta}.
\end{equation}
This is a forward upper bound; the negative boundary commutator has precisely the useful sign for this argument. No backward pointwise monotonicity of $a_R$ is asserted.

Since $|a_R(t)|\le CR\norm{U(t)}_2\norm{\grad U(t)}_2\le CR$, integration gives
\begin{equation}\label{averagebound}
 \frac1T\int_{-T}^0\norm{\grad U(t)}_2^q\,dt\le C(R/T+R^{-\beta}).
\end{equation}
First taking $T\to\infty$ at fixed $R$ and then $R\to\infty$ proves \eqref{avg}. Alternatively choose $R=T^{1/(1+\beta)}$ for $T\ge1$, giving
\begin{equation}\label{quantavg}
 \int_{-T}^0\norm{\grad U(t)}_2^q\,dt\le C T^{1-\delta},\qquad \delta=\frac{\beta}{1+\beta}.
\end{equation}
There are therefore times $t_n\in[-T_n',-T_n'/2]$, for any sequence $T_n'\to\infty$, such that $k_n:=\norm{\grad U(t_n)}_2\lesssim |t_n|^{-\delta/q}$. (Here $T_n'$ are independent of the exit times.) In particular $k_n\to0$.

\section{Recovery of critical mass and the ground state}
By the global potential bound and Gagliardo--Nirenberg interpolation, $E(U(t_n))\to0$. Energy conservation implies $E(U)=0$. If $M(U)<M_c$, then \eqref{GN} and \eqref{remainder} give
\[
0=E(U(t_n))\ge\tfrac12\left[1-(M(U)/M_c)^{2/d}\right]k_n^2-Ck_n^q>0
\]
for large $n$, because $q>2$ and $k_n>0$ for a nonzero $L^2$ solution. This contradiction proves $M(U)=M_c$. In particular, the construction loses no mass. Moreover, $E(U)=0$ and $\int G(|U(0)|^2)\,dx=\kappa^2$ give $\norm{\grad U(0)}_2=\kappa$, which with \eqref{limbounds} proves \eqref{kappa}.

Define $\lambda_n=\norm{\grad Q}_2/k_n$ and $P_n(y)=\lambda_n^{d/2}U(t_n,\lambda_n y)$. These profiles have the mass and gradient norm of $Q$, and
\[
 0\le E_0(P_n)=\lambda_n^2 E_0(U(t_n))\lesssim\lambda_n^{-d\sigma}\to0.
\]
The same sharp-inequality compactness argument as in Lemma~\ref{sign} yields \eqref{profile}. It applies to any sequence of negative times along which the kinetic norm tends to zero, not just to the selected sequence.

\paragraph{Mass flux at critical mass.} Since $M(U)=M_c$ and $E(U)=0$, the mass flux is smaller than the Cauchy--Schwarz inequality suggests. The following argument is due to Banica \cite{Banica2004}.

\begin{lemma}\label{flux}
Let $\psi\in C^\infty(\R^d)$ be real with bounded gradient. For all $t\le0$,
\begin{equation}\label{banica}
 \left|\operatorname{Im}\int \bar U\,\grad\psi\cdot\grad U\,dx\right|
 \le\bigl(2E_0(U(t))\bigr)^{1/2}\norm{U\grad\psi}_2
 \le C\norm{\grad U(t)}_2^{q/2}\norm{U\grad\psi}_2 .
\end{equation}
In particular, if $\psi$ is bounded and $|\grad\psi|\le C/R$, then
\begin{equation}\label{fluxR}
 \left|\frac{d}{dt}\int\psi|U(t)|^2\,dx\right|\le\frac CR\norm{\grad U(t)}_2^{q/2}.
\end{equation}
\end{lemma}
\begin{proof}
For real $\theta$ the function $e^{i\theta\psi}U(t)$ has mass $M_c$, so \eqref{GN} gives
\[
 0\le E_0(e^{i\theta\psi}U)=E_0(U)+\theta\operatorname{Im}\int\bar U\,\grad\psi\cdot\grad U\,dx
 +\frac{\theta^2}{2}\int|\grad\psi|^2|U|^2\,dx .
\]
The discriminant of this quadratic polynomial in $\theta$ is nonpositive, which is the first inequality in \eqref{banica}. Since $E(U)=0$, \eqref{remainder} gives $E_0(U)=E_0(U)-E(U)\le C\norm{\grad U}_2^q$, which is the second. Finally, $\frac{d}{dt}\int\psi|U|^2=2\operatorname{Im}\int\bar U\,\grad\psi\cdot\grad U$, and \eqref{fluxR} follows.
\end{proof}

\paragraph{Polynomial scale bounds.} The lower bound in \eqref{bounds} follows from \eqref{quantavg} with $a_*=\delta/q$. For the upper bound, H\"older's inequality and \eqref{quantavg} give
\begin{equation}\label{fluxint}
 \int_{-T}^0\norm{\grad U(t)}_2^{q/2}\,dt
 \le T^{1/2}\left(\int_{-T}^0\norm{\grad U(t)}_2^q\,dt\right)^{1/2}
 \le CT^{1-\delta/2}=CT^{b_*},
\end{equation}
because $1-\delta/2=(2d-1)/(3d-2)=b_*$.
Let $\chi_R$ be a smooth spatial cutoff equal to one on $r\le R$ and zero on $r\ge2R$, and choose $R=C_1T^{b_*}$ with $C_1$ large enough. Since $U(0)$ has mass $M_c$, \eqref{fluxR} and \eqref{fluxint} show that the mass inside $2R$ remains at least $M_c/2$ at time $-T$ for all sufficiently large $T$. Now take $T=|t_n|$ and choose $r_0>0$ so that $\int_{|y|\le r_0}|Q|^2<M_c/4$. By the strong $L^2$ convergence in \eqref{profile}, one must have $2R/\lambda_n>r_0$ for large $n$. This proves the upper bound. Theorem~\ref{main} follows.\hfill$\square$

\begin{remark}[A slightly better rate]\label{better}
The radial Sobolev estimate in Section~4 in fact gives $\int_{r>R}|U|^{p_c}\lesssim R^{-\beta}\norm{\grad U}_2^{2/d}$. By Young's inequality this is at most $\frac{c_0}{2C}\norm{\grad U}_2^q+C'R^{-\beta'}$ with $\beta'=\beta q/(q-2/d)\in(\beta,2)$. Hence \eqref{quantavg} holds with $\delta$ replaced by $\delta'=\beta'/(1+\beta')$, and \eqref{bounds} holds with $a_*$ and $b_*$ replaced by $\delta'/q$ and $1-\delta'/2$. We use the simpler exponents throughout.
\end{remark}

\section{Identification of the non-free asymptotic state}
We now prove Theorem~\ref{ac} and Corollary~\ref{cor:ac}.

\paragraph{Exterior region.} Let $b_*<\gamma<1$, $T\ge1$ and $R=T^\gamma$. Choose a smooth cutoff $\theta_R$ equal to one on $|x|\le R/2$ and zero on $|x|\ge R$, with $|\grad\theta_R|\le C/R$. By \eqref{fluxR} and \eqref{fluxint},
\[
 \int_{|x|>R}|U(-T)|^2\,dx\le\int(1-\theta_R)|U(0)|^2\,dx+CT^{b_*-\gamma}\longrightarrow0
 \qquad(T\to\infty),
\]
since $U(0)\in L^2$. This proves \eqref{wlhigh}.

\paragraph{Vanishing of the free component.} Let $\phi\in L^2$ and fix $\gamma$ as above. Then
\[
 |\ip{\phi}{e^{-it\Delta}U(t)}|=|\ip{e^{it\Delta}\phi}{U(t)}|
 \le\sqrt{M_c}\,\norm{\mathbf1_{|x|\le|t|^\gamma}e^{it\Delta}\phi}_2
 +\norm{\phi}_2\norm{\mathbf1_{|x|>|t|^\gamma}U(t)}_2 .
\]
The second term tends to zero by \eqref{wlhigh}. For $\phi\in L^1\cap L^2$ the dispersive estimate bounds the norm in the first term by $C|t|^{-d(1-\gamma)/2}\norm{\phi}_1$, and the case of general $\phi\in L^2$ follows by density. Hence $e^{-it\Delta}U(t)\rightharpoonup0$ in $L^2$, and also in $H^1$ because $U$ is bounded in $H^1$. If \eqref{decomp} holds, then $f$ is the weak limit of $e^{-it\Delta}U(t)$, so $f=0$ and $\norm{U(t)-W(t)}_2\to0$. The mass and energy of $U$ are given by \eqref{ME}.

\paragraph{Spreading along $t_n$ and failure of tightness.} For every fixed $R$, H\"older's and Sobolev's inequalities give
\begin{equation}\label{fixedball}
\int_{|x|\le R}|U(t_n)|^2\,dx\le CR^2 k_n^2\longrightarrow0.
\end{equation}
With \eqref{wlhigh} this shows that $U$ is weakly localized along $t_n$. Suppose $U(t)=e^{it\Delta}f+L(t)+o_{L^2}(1)$ with $L$ uniformly spatially tight. Free waves have vanishing mass in every fixed ball, so $e^{-it\Delta}L(t)\rightharpoonup0$ in $L^2$, and the previous step gives $f=0$ and $\norm{U(t)-L(t)}_2\to0$. By \eqref{fixedball} the mass of $L(t_n)$ in every fixed ball tends to zero, so tightness forces $\norm{L(t_n)}_2\to0$. This contradicts $M(U)=M_c>0$. Taking $f=0$ shows that $U$ itself is not uniformly spatially tight. This completes the proof of Theorem~\ref{ac}.\hfill$\square$

\paragraph{Proof of Corollary~\ref{cor:ac}.} Free waves have vanishing mass in every fixed ball and, by the previous argument, in $|x|\le|t|^\gamma$ for $\gamma<1$. Hence $e^{-it\Delta}L(t)\rightharpoonup0$ and $e^{-it\Delta}W(t)\rightharpoonup0$ in $L^2$, so $f$ is the weak limit of $e^{-it\Delta}U(t)$ and $f=0$. Along $t_n$, \eqref{fixedball} and \eqref{defwl} show that the mass of $L(t_n)$ in every fixed ball tends to zero. By tightness $\norm{L(t_n)}_2\to0$, and since $\norm{L(t)}_2$ converges, $\norm{L(t)}_2\to0$. Therefore $U(t)=W(t)+o_{L^2}(1)$ is weakly localized.

Suppose now that $\norm{\grad U(s_n)}_2\ge\eta>0$ for some $s_n\to-\infty$. Since $E(U)=0$, $\int G(|U(s_n)|^2)\,dx=\norm{\grad U(s_n)}_2^2\ge\eta^2$. The sequence $U(s_n)$ is bounded in radial $H^1$ and its mass in every fixed ball tends to zero, so $U(s_n)\rightharpoonup0$ in $H^1$ and $U(s_n)\to0$ in $L^{p_c}$ by radial compactness. Then $\int G(|U(s_n)|^2)\,dx\to0$, a contradiction. Thus $\norm{\grad U(t)}_2\to0$, and the last statement follows from Section~5, where \eqref{profile} is proved along any sequence on which the kinetic norm tends to zero.\hfill$\square$

\begin{remark}[Balanced phase-space scales along the sequence]\label{balanced}
The profile convergence \eqref{profile} gives more. For suitable fixed positive $r_1<r_2$ and $p_1'<p_2'$, all but an arbitrarily small fixed fraction of the mass of $U(t_n)$ lies in the spatial annulus $r_1\lambda_n\le|x|\le r_2\lambda_n$, and likewise in the momentum annulus $p_1'/\lambda_n\le|p|\le p_2'/\lambda_n$, by strong $L^2$ convergence and Plancherel. By \eqref{bounds}, a subsequence has
\[
 \frac{\log\lambda_n}{\log|t_n|}\longrightarrow a\in[a_*,b_*]\subset(0,1).
\]
Its characteristic scales are $|t_n|^{a+o(1)}$ in position and $|t_n|^{-a+o(1)}$ in momentum. In the language of phase-space channels $F_1(r/|t|^a)F_2(|p|\,|t|^b)$, this is the balanced case $a=b$, in the sense of subsequential logarithmic scales. It is a statement about the sequence $t_n$; a fixed value of $a$ for the entire trajectory is not asserted.
\end{remark}

\section{Comments on the proof and the result}
\subsection{Why the choice of saturation matters}
The positive higher-order focusing term is essential to this proof: it makes the leading correction to the energy negative and the dilation defect negative at low density. At high density the potential is bounded and remains attractive. The simple rational saturation $g(\rho)=\rho^{2/d}/(1+\varepsilon\rho^{2/d})$ instead has a defocusing leading correction and does not give Lemma~\ref{sign}. The theorem is for the designed equation \eqref{nls}, not a claim for every saturated NLS.

\subsection{A genuinely time-dependent asymptotic state}
The asymptotic state need not be stationary after a fixed dilation. Different spreading sequences may give different logarithmic scaling exponents. They are observations of one trajectory, not different solutions. In fact \eqref{avg} implies, for every $\eta>0$,
\[
\frac1T\bigl|\{t\in[-T,0]:\norm{\grad U(t)}_2\ge\eta\}\bigr|\longrightarrow0.
\]
Thus spreading occurs for an asymptotically full proportion of negative times. Without asymptotic completeness, the proof does not exclude short returns to smaller scales; Corollary~\ref{cor:ac} excludes them under asymptotic completeness. A unique scaling law is not proved in either case.

\subsection{Formal prediction of a sharper exponent}
For comparison, write a modulated approximation
\[
U_{\rm app}(t,x)=\lambda^{-d/2}Q(x/\lambda)
\exp\!\left(i\gamma(t)+i\frac{\dot\lambda}{4\lambda}|x|^2\right).
\]
Let $I_Q=\int |y|^2 Q^2\,dy$. Its leading energy balance at zero energy is
\[
\frac{I_Q}{8}\dot\lambda^2-\frac{c}{p_1}\norm{Q}_{p_1}^{p_1}\lambda^{-q}\approx0.
\]
The negative branch formally predicts
\[
 \lambda(t)\sim C|t|^{2/(q+2)}=C|t|^{2/(4+d\sigma)}.
\]
This exponent is below $1/2$. For $\lambda\sim |t|^a$ with $a<1/2$, the rescaled acceleration term $\lambda^3\ddot\lambda$ tends to zero; thus the leading elliptic profile is the usual exponentially decaying $Q$. The quadratic phase yields a core dilation of order $-|t|^{2a-1}$, which tends to zero rather than a negative constant. For comparison, the critical-power minimal-mass classification of Merle \cite{Merle1993} concerns the unmodified equation, while Le Coz, Martel and Rapha\"el \cite{LeCozMartelRaphael2016} obtain modified finite-time concentration rates for a double-power equation with a lower-power focusing correction. Neither result directly gives the infinite-time spreading law here. These are formal modulation predictions; deriving the sharp rate requires estimates beyond the compactness proof. The choice $\sigma=2/d$ gives the formal exponent $1/3$, but satisfies the strict subcritical restriction \eqref{range} only for $d=3$.

\subsection{Scope and technical inputs}
The proof uses the radial embedding, the sharp mass-critical Gagliardo--Nirenberg inequality and its optimizer characterization, standard global $H^1$ theory for the bounded saturating nonlinearity, and localized virial identities. Radial symmetry avoids translations and makes the nonlinear boundary error uniformly small. A nonradial extension would require additional compactness and tail control. No spectral stability, soliton modulation, or exact square-root self-similar reference trajectory is used.

\subsection{Stability, genericity and localized potentials}\label{sec:expect}
Remarks~\ref{rem:nonlin} and~\ref{rem:data} are proved here. Remarks~\ref{rem:mass} and~\ref{rem:pot} describe what we expect and rest on formal arguments. The two-dimensional case is discussed separately in Section~\ref{sec:expect2d}.

\begin{remark}[Changes of the nonlinearity]\label{rem:nonlin}
The particular formula \eqref{nls} is not essential. The proofs of Theorems~\ref{main} and~\ref{ac} use only that $g\in C([0,\infty))\cap C^1((0,\infty))$ is real, that $g$ and $\rho g'(\rho)$ are bounded, and that
\[
 g(\rho)=\rho^{2/d}+c\rho^{2/d+\sigma}+o(\rho^{2/d+\sigma})\quad(\rho\downarrow0),\qquad c>0,
\]
with $\sigma$ as in \eqref{range}. The weakly localized solution therefore persists under any change of the nonlinearity within this class. The change must preserve the critical leading power and the sign of the first correction. The argument does not apply if $c<0$.
\end{remark}

\begin{remark}[Initial data and the sign of the energy]\label{rem:data}
Complete spreading requires nonnegative energy. Let $u$ be a radial $H^1$ solution whose mass in every fixed ball tends to zero along some sequence $s_n$. As in the proof of Corollary~\ref{cor:ac}, $\int G(|u(s_n)|^2)\,dx\to0$, so $E(u)=\lim\frac12\norm{\grad u(s_n)}_2^2\ge0$. Data with negative energy exist arbitrarily close to $U(0)$ in radial $H^1$: the solution $U$ is not stationary, so $U(0)$ is not a critical point of $E$, while $E(U(0))=0$. Hence the set of data whose solutions spread completely contains no neighborhood of $U(0)$. This does not exclude solutions of negative energy with a weakly localized \emph{part}, in addition to a localized part. An open set of solutions that spread completely, up to radiation, would have to lie in the region $E\ge0$.
\end{remark}

\begin{remark}[Mass needed for a weakly localized part]\label{rem:mass}
As for solitons, enough $L^2$ mass is needed. At low amplitude the equation is close to the mass-critical NLS, for which all solutions with mass below $M_c$ scatter \cite{Dodson2015}. We therefore expect that a weakly localized part has mass at least $M_c$. A localized part of negative energy also has a minimal mass $m_0>0$, because $\int G(|u|^2)\,dx\le C M(u)^{2/d}\norm{\grad u}_2^2$. For \eqref{nls}, a localized part of negative energy together with a weakly localized part should thus require total mass at least $m_0+M_c$. In particular we do not expect a weakly localized part for data of negative energy near $U(0)$, whose total mass is close to $M_c$.
\end{remark}

\begin{remark}[Adding a localized potential]\label{rem:pot}
Let $V_{\rm ext}(x)$ be a smooth real radial potential with $|V_{\rm ext}(x)|\lesssim\langle x\rangle^{-\mu}$, $\mu\ge3$, and add the term $V_{\rm ext}u$ to the right side of \eqref{nls}. We expect that the equation still has solutions with a weakly localized part, possibly together with a bound state and radiation, provided the mass is sufficient. A bound state of $V_{\rm ext}$ may have small mass and negative energy, so such solutions may have negative total energy.

The formal reason is as follows. On a profile of scale $\lambda$ the potential energy is of order $\lambda^{-\min(d,\mu)}$, with an additional logarithm if $\mu=d$. The term which drives the spreading is of order $\lambda^{-q}=\lambda^{-(2+d\sigma)}$. The potential is formally negligible if $\min(d,\mu)>2+d\sigma$.
\begin{itemize}
 \item For $d\ge4$, \eqref{range} gives $2+d\sigma<4\le d$. The potential is formally negligible if $\mu\ge4$, and also if $\mu\ge3$ and $\sigma<1/d$.
 \item For $d=3$ it is formally negligible if $\sigma<1/3$. If $\sigma>1/3$, the potential dominates the nonlinear correction. For $\mu>3$ its effect should then depend on the sign of the scattering length of $V_{\rm ext}$, and the spreading rate may change.
\end{itemize}
A proof needs more than Lemma~\ref{sign}. In the energy space one has only $|\int V_{\rm ext}|u|^2\,dx|\lesssim\norm{\grad u}_2^2$, whereas $o(\norm{\grad u}_2^q)$ is required. The missing ingredient is an estimate showing that the spreading part is of size $\lambda^{-d/2}$ near the origin. These expectations can also be tested numerically.
\end{remark}

\clearpage
\section{Extension to two spatial dimensions}\label{sec:twoD}
The restriction $d\ge3$ in the preceding sections is not needed for the existence construction itself. The purpose of this section is to record the two-dimensional theorem, the changes in its proof, and the relation to the general scattering theory in Sections~\ref{sec:2dscattering} and~\ref{sec:ballistic}. The argument uses time averaging of a localized dilation identity, not an integrable $t^{-d/2}$ dispersive bound.

\subsection{Equation and theorem}
For $d=2$ the mass-critical focusing nonlinearity is cubic. Fix arbitrary $c,\varepsilon,\sigma>0$ and set
\begin{equation}\label{2dnls}
 i\partial_t U=-\Delta U-g_2(|U|^2)U,\qquad
 g_2(\rho)=\frac{\rho+c\rho^{1+\sigma}}{1+\varepsilon\rho^{1+\sigma}}.
\end{equation}
Here $g_2(\rho)>0$ for $\rho>0$, $g_2(\rho)\to c/\varepsilon$ as $\rho\to\infty$, and
\[
 g_2(\rho)=\rho+c\rho^{1+\sigma}+o(\rho^{1+\sigma})\quad(\rho\downarrow0).
\]
Write $G_2(\rho)=\int_0^\rho g_2(s)\,ds$ and use the mass and energy in \eqref{energy} with $G=G_2$. Let $Q$ be the positive radial ground state of $-\Delta Q+Q-Q^3=0$ on $\R^2$ and $M_c=\norm{Q}_2^2$.

\begin{theorem}[Two-dimensional existence and spreading]\label{thm:2d}
For every $c,\varepsilon,\sigma>0$ there is $k_0>0$ such that for every $\kappa\in(0,k_0)$ equation \eqref{2dnls} admits a nonzero global radial solution $U\in C(\R;H^1(\R^2))$ of mass $M_c$ and energy zero, with $\sup_{t\le0}\norm{\grad U(t)}_2=\norm{\grad U(0)}_2=\kappa$. It satisfies
\begin{equation}\label{2davg}
 \lim_{T\to\infty}\frac1T\int_{-T}^0\norm{\grad U(t)}_2^{2+2\sigma}\,dt=0.
\end{equation}
There exist $t_n\to-\infty$, phases $\gamma_n$ and scales $\lambda_n\to\infty$ such that
\begin{equation}\label{2dprofile}
 \lambda_n e^{-i\gamma_n}U(t_n,\lambda_n y)\longrightarrow Q(y)
 \quad\text{strongly in }H^1(\R^2).
\end{equation}
The scales may be chosen with
\begin{equation}\label{2dbounds}
 |t_n|^{a_2}\lesssim\lambda_n\lesssim |t_n|^{3/4},
 \qquad a_2=\frac1{4+4\sigma}.
\end{equation}
In particular, $U$ does not scatter freely and cannot be represented at past infinity as a free wave plus a uniformly spatially tight state, with an $o_{L^2}(1)$ remainder. These conclusions do not require asymptotic completeness.
\end{theorem}

\subsection{Proof: small-gradient dilation and compactness}
The boundedness of $g_2$ and $\rho g_2'(\rho)$ gives the same global $H^1$ theory as in Section~2. The two-dimensional sharp inequality is
\begin{equation}\label{2dgn}
 \norm{u}_4^4\le \frac{2}{M_c}M(u)\norm{\grad u}_2^2,
 \qquad E_0(u)=\tfrac12\norm{\grad u}_2^2-\tfrac14\norm{u}_4^4.
\end{equation}
Unlike the case $d\ge3$, the embedding $H^1(\R^2)\hookrightarrow L^p(\R^2)$ holds for every finite $p\ge2$, and its radial version is compact for $2<p<\infty$. Thus no upper restriction on the finite exponent $\sigma$ is needed.

For $\mathcal D_2(\rho)=4G_2(\rho)-2\rho g_2(\rho)$, the low-density expansions are
\begin{align*}
 G_2(\rho)&=\tfrac12\rho^2+\frac{c}{2+\sigma}\rho^{2+\sigma}+o(\rho^{2+\sigma}),\\
 \mathcal D_2(\rho)&=-\frac{2c\sigma}{2+\sigma}\rho^{2+\sigma}+o(\rho^{2+\sigma}).
\end{align*}
Globally, $|G_2(\rho)|+|\rho g_2(\rho)|\le C\rho^2$ and $|\mathcal D_2(\rho)|+|G_2(\rho)-\rho^2/2|\le C\rho^{2+\sigma}$. For bounded mass, Gagliardo--Nirenberg interpolation gives
\[
 |E(u)-E_0(u)|\le C\norm{u}_{4+2\sigma}^{4+2\sigma}
 \le C k^{2+2\sigma},\qquad k=\norm{\grad u}_2.
\]
If $M(u)\le M_c$, $E(u)\le0$ and $k\to0$, then $v(y)=k^{-1}u(y/k)$ has gradient norm one and $0\le E_0(v)\le Ck^{2\sigma}$. The radial compactness and equality argument of Lemma~\ref{sign} gives strong $H^1$ convergence, along a subsequence, to a phase multiple of the normalized ground state $Q_*$. In particular strong $L^{4+2\sigma}$ convergence and the global bound on $\mathcal D_2$ give
\[
 k^{-2-2\sigma}\int \mathcal D_2(|u|^2)\,dx
 \longrightarrow -\frac{2c\sigma}{2+\sigma}\norm{Q_*}_{4+2\sigma}^{4+2\sigma}<0.
\]
Therefore there are $k_0,c_0>0$ such that every nonzero radial $u$ with $M(u)\le M_c$, $E(u)\le0$ and $k\le k_0$ satisfies
\begin{equation}\label{2dsign}
 \int \mathcal D_2(|u|^2)\,dx\le -c_0 k^{2+2\sigma}.
\end{equation}

Take $u_n(0,x)=L_n^{-1}Q(x/L_n)$ with $L_n\to\infty$. Then $M(u_n)=M_c$ and
\[
 E_n=E(u_n)=-\frac{c}{4+2\sigma}L_n^{-2-2\sigma}
 \norm{Q}_{4+2\sigma}^{4+2\sigma}+o(L_n^{-2-2\sigma})\to0^-.
\]
Fix $0<\kappa<k_0$, take $L_n>\norm{\grad Q}_2/\kappa$, and let $T_n$ be the first positive time when $\norm{\grad u_n(T_n)}_2=\kappa$. As in Section~3, if the exit never occurred, \eqref{2dsign} and the full virial identity would imply $V_n(t)\le V_n(0)+8E_nt^2$, which is impossible. The gradient persistence estimate yields $T_n\to\infty$. Set $U_n(t)=u_n(T_n+t)$ for $-T_n\le t\le0$.

The compactness argument of Section~3 applies unchanged with the two-dimensional radial embedding. It produces a global radial solution $U$ with $M(U)\le M_c$, $E(U)\le0$, and $\sup_{t\le0}\norm{\grad U(t)}_2\le\kappa$. At $t=0$ the identity $\int G_2(|U_n(0)|^2)=\kappa^2-2E_n$ and strong radial $L^4$ convergence show that $\int G_2(|U(0)|^2)=\kappa^2$. Hence the limiting solution is nonzero.

\subsection{Localized dilation and recovery of the critical mass}
Use the same $A_R$ as in Section~4. The kinetic boundary term in \eqref{boundary} remains nonpositive. The higher-order linear term is $O(R^{-2})$. The radial Sobolev estimate now reads
\[
 |U(t,r)|^2\lesssim r^{-1}\norm{U(t)}_2\norm{\grad U(t)}_2,
 \qquad \int_{r>R}|U(t)|^4\,dx\lesssim R^{-1}.
\]
The nonlinear pressure is bounded by $C|U|^4$, so the boundary error is uniformly $O(R^{-1})$. Combining the localized commutator identity with \eqref{2dsign}, we get
\begin{equation}\label{2dlocal}
 \frac{d}{dt}\ip{U}{A_R U}\le -c_0\norm{\grad U}_2^{2+2\sigma}+CR^{-1},\qquad R\ge1.
\end{equation}
Since $|\ip{U}{A_R U}|\lesssim R$, integration proves
\[
 \frac1T\int_{-T}^0\norm{\grad U(t)}_2^{2+2\sigma}\,dt
 \lesssim R/T+R^{-1}.
\]
Taking $R=T^{1/2}$ gives a bound $CT^{-1/2}$ for $T\ge1$. In particular \eqref{2davg} holds, and there exist times $t_n\in[-S_n,-S_n/2]$, $S_n\to\infty$, with $k_n=\norm{\grad U(t_n)}_2\lesssim |t_n|^{-a_2}$. Energy conservation and the bound $G_2(\rho)\le C\rho^2$ yield $E(U)=0$. If $M(U)<M_c$, then
\[
 0=E(U(t_n))\ge\tfrac12(1-M(U)/M_c)k_n^2-Ck_n^{2+2\sigma}>0
\]
for large $n$, a contradiction. Hence $M(U)=M_c$, and $\norm{\grad U(0)}_2=\kappa$ because $E(U)=0$ and $\int G_2(|U(0)|^2)=\kappa^2$. Setting $\lambda_n=\norm{\grad Q}_2/k_n$, sharp-inequality compactness proves \eqref{2dprofile} exactly as in Section~5. This also recovers the full mass in the compactness limit and gives the lower bound of \eqref{2dbounds}.

For the upper bound we use the mass flux estimate of Lemma~\ref{flux}. Its proof applies verbatim in dimension two, with \eqref{2dgn} in place of \eqref{GN}, and gives, for real $\psi$ with $|\grad\psi|\le C/R$ and $t\le0$,
\begin{equation}\label{2dflux}
 \left|\frac{d}{dt}\int\psi|U(t)|^2\,dx\right|\le\frac CR\norm{\grad U(t)}_2^{1+\sigma},
 \qquad \int_{-T}^0\norm{\grad U(t)}_2^{1+\sigma}\,dt\lesssim T^{1/2}\bigl(T^{1/2}\bigr)^{1/2}=T^{3/4}.
\end{equation}
With $R=C_1T^{3/4}$ and $C_1$ sufficiently large, at least half the mass stays inside $2R$ at time $-T$ for all sufficiently large $T$. Applied along $t_n$, the strong rescaled convergence to $Q$ implies $\lambda_n\lesssim |t_n|^{3/4}$. This proves \eqref{2dbounds}. As in Remark~\ref{better}, the exponents $a_2$ and $3/4$ can be improved slightly, to $1/(3+4\sigma)$ and $(2+3\sigma)/(3+4\sigma)$.

\subsection{Exclusion of free and strongly localized asymptotics}
The only change in the local mass argument is that the homogeneous Sobolev inequality used for \eqref{fixedball} is unavailable in dimension two. Instead, for fixed $R$, \eqref{2dgn} gives
\begin{equation}\label{2dlocalmass}
 \int_{|x|\le R}|U(t_n,x)|^2\,dx
 \le |B_R|^{1/2}\norm{U(t_n)}_4^2\lesssim R\sqrt{M_c}\,k_n\longrightarrow0.
\end{equation}
Suppose $U(t)=e^{it\Delta}f+L(t)+o_{L^2}(1)$, where $L(t)$ is uniformly spatially tight about the origin. Free waves have vanishing mass in each fixed ball (first use dispersive decay for $L^1\cap L^2$ data, then density). Equation \eqref{2dlocalmass} and tightness imply $\norm{L(t_n)}_2\to0$. For each fixed $\eta>0$, the momentum cutoff then gives
\[
 \norm{\mathbf1_{|p|>\eta} f}_2\le \eta^{-1}k_n+o(1)\longrightarrow0.
\]
Thus $f=0$, since an $L^2$ function cannot have Fourier support at a single point. This contradicts $M(U)=M_c>0$. The same argument with $L=0$ excludes pure scattering. This completes the proof of Theorem~\ref{thm:2d}.\hfill$\square$

\subsection{Asymptotic completeness and the balanced channel}
The constructed solution is weakly localized along $t_n$, by \eqref{2dlocalmass} and the following exterior bound, which holds for all times and does not depend on $\sigma$: for each $3/4<\gamma<1$, its mass outside $|x|\le |t|^\gamma$ tends to zero as $t\to-\infty$. Indeed, by \eqref{2dflux} on $[t,0]$ with a cutoff equal to one on $|x|\le |t|^\gamma/2$ and zero beyond $|t|^\gamma$, the accumulated flux is $O(|t|^{3/4-\gamma})$, and the initial tail tends to zero. As in Section~6, it follows that $e^{-it\Delta}U(t)\rightharpoonup0$ in $H^1$. Thus the free component vanishes and $U$ is its own non-free asymptotic state, with mass $M_c$ and energy zero. No asymptotic completeness is needed. Under asymptotic completeness in the form \eqref{acsplit}, Corollary~\ref{cor:ac} holds in dimension two with the same proof, using \eqref{2dlocalmass} in place of \eqref{fixedball}: $U$ is weakly localized for all times and $\norm{\grad U(t)}_2\to0$.

Along the spreading sequence, the rescaled ground-state convergence gives simultaneous concentration at position and momentum scales $\lambda_n$ and $\lambda_n^{-1}$. After subsequence extraction, $\log\lambda_n/\log|t_n|\to a\in[a_2,3/4]$. This is a balanced scale $a=b$ in the sense of Remark~\ref{balanced}.

These facts concern the constructed solution only. For arbitrary radial $H^1$ solutions in two dimensions, the free-channel theorem of Section~\ref{sec:2dscattering} and the sub-ballistic propagation theorem of Section~\ref{sec:ballistic} supply a decomposition into a free wave and a sub-ballistic state.

\subsection{What is genuinely harder in dimension two?}
The existence proof above needs no time-integrable dispersive estimate. The usual free bound $\norm{e^{it\Delta}f}_\infty\lesssim |t|^{-1}\norm{f}_1$ is borderline for a Cook argument using only this decay. Also the radial Sobolev bound gives $g_2(|U|^2)\lesssim r^{-1}$ in the exterior, whereas the corresponding bound in dimension $d\ge3$ is $r^{-2(d-1)/d}$. These are potential difficulties for establishing a general channel decomposition from the same higher-dimensional propagation estimates; they do not prove that such a decomposition fails, nor that modified scattering is required. For the construction, the $R^{-1}$ boundary error is sufficient because the order of limits is first large time and then large radius. The borderline estimates require a different argument in dimension two. Section~\ref{sec:2dscattering} below resolves the free-channel construction by working at fixed positive energy; Section~\ref{sec:ballistic} proves sub-ballistic localization of the complementary state by an exterior radial momentum argument adapted from \cite{SofferStewartWu2026}.

\subsection{Formal rate and conclusion}\label{sec:rate2d}
The energy calculation of Section~7 predicts $\lambda(t)\sim C|t|^{1/(2+\sigma)}$; for $\sigma=1$ this is the saturated cubic--quintic model with predicted exponent $1/3$, whereas the proved exponents are $1/8$ from below and $3/4$ from above. The prediction is not needed for nontriviality and remains unproved by this method. Different subsequential scaling exponents are compatible with the same time-dependent state of zero energy.

In summary, the existence and spreading result extends to all $d\ge2$, with any finite $\sigma>0$ in dimension two and the original restriction \eqref{range} in higher dimensions.

\subsection{Stability, genericity and localized potentials in dimension two}\label{sec:expect2d}
\begin{remark}[Nonlinearity, data and mass]\label{rem:2d}
Remarks~\ref{rem:nonlin} and~\ref{rem:data} hold in dimension two with the same proofs, for any finite $\sigma>0$. The expectation of Remark~\ref{rem:mass} is also the same: a weakly localized part should need mass at least $M_c=\norm{Q}_2^2$. What is easier in dimension two is binding. A nonzero smooth, rapidly decaying potential with $\int V_{\rm ext}\le0$ has a bound state, however weak it is \cite{Simon1976}. This helps the localized part, not the weakly localized one.
\end{remark}

\begin{remark}[Adding a localized potential in dimension two]\label{rem:2dpot}
Let $V_{\rm ext}$ be smooth, real and radial with $|V_{\rm ext}(x)|\lesssim\langle x\rangle^{-3}$. In dimension two such a potential is never formally negligible, however fast it decays. A direct count gives an energy of order $\lambda^{-2}$ on a profile of scale $\lambda$, the same order as the kinetic energy. The low-energy scattering in dimension two reduces this to order $\lambda^{-2}/\log\lambda$, which is still larger than the nonlinear correction $\lambda^{-2-2\sigma}$ for every $\sigma>0$. For a generic potential, the effective interaction on the part orthogonal to the bound states is repulsive at low energy, whatever the sign of $V_{\rm ext}$.

We still expect solutions with a weakly localized part when there is enough mass, possibly together with a bound state and radiation, and possibly with negative total energy. The mass of the weakly localized part is then probably slightly larger than $M_c$, and the rate in Section~\ref{sec:rate2d} should change. We have no formal prediction for the new rate. This case is therefore different from $d\ge4$, and also from $d=3$ with $\sigma<1/3$, where the potential is formally negligible.
\end{remark}

\section{Existence of the free scattering channel in two dimensions}\label{sec:2dscattering}
We now establish the free channel for arbitrary radial $H^1$ solutions of \eqref{2dnls}, without assuming the general asymptotic completeness theorem. The key is to localize first to a \emph{fixed positive-energy band}, construct the channel there, and then exhaust the nonzero momentum spectrum. No uniform estimate at the zero-energy threshold is needed. The free-channel construction is related to the propagation framework of \cite{SofferWu2026,Soffer2024}; the fixed-band radial argument below is proved directly for the present two-dimensional model. In particular, the auxiliary positive potential discussed in connection with two-dimensional threshold regularity is unnecessary for this step.

Write $H_0=p^2=-\Delta$ and $S(t)=e^{-itH_0}=e^{it\Delta}$. We give the proof at positive infinity; time reversal, $u(t)\mapsto\overline{u(-t)}$, gives the result at negative infinity. For a smooth radial cutoff $0\le\chi\le1$, equal to one on the unit ball, zero outside the ball of radius two, and nonincreasing in the radial variable, set
\begin{equation}\label{sc:J}
 J_0(t)=\chi(x/t^\alpha),\qquad 0<\alpha<\tfrac12,\quad t\ge1.
\end{equation}
Let $P=\varphi(p)$, where $\varphi\in C_c^\infty(\R^2)$ is supported in a fixed annulus $\delta\le |p|\le K$ with $0<\delta<K<\infty$. Thus $P$ localizes to energies between $\delta^2$ and $K^2$.

\begin{theorem}[Two-dimensional free-channel scattering]\label{thm:2dscattering}
Let $u\in C(\R;H^1(\R^2))$ be a radial solution of \eqref{2dnls}. Then $\sup_t\norm{u(t)}_{H^1}<\infty$, by conservation of mass and energy and the boundedness of $g_2$ (Section~2), and there exist unique $f_+,f_-\in H^1(\R^2)$ such that
\begin{equation}\label{sc:weak}
 S(-t)u(t)\rightharpoonup f_\pm\quad\text{in }H^1,\qquad t\to\pm\infty.
\end{equation}
For every fixed annular multiplier $P$ as above and every $0<\alpha<1/2$,
\begin{equation}\label{sc:strong}
 \lim_{t\to\pm\infty}\norm{\chi(x/|t|^\alpha)P S(-t)u(t)-P f_\pm}_2=0.
\end{equation}
In physical coordinates this is the strong channel wave-operator limit
\begin{equation}\label{sc:physical}
 s\!\!\lim_{t\to\pm\infty}S(-t)
 \chi\!\left(\frac{x-2tp}{|t|^\alpha}\right)P u(t)=P f_\pm.
\end{equation}
Here the vector operator $x-2tp$ is understood through unitary conjugation of $x$. The notation $s\!\lim$ denotes norm convergence of the displayed vectors.

The cutoffs can be removed after taking the time limit. More precisely, for any exhausting sequence of smooth annular multipliers $P_j$ bounded by one and converging strongly to the identity,
\begin{equation}\label{sc:iterated}
 f_\pm=\lim_{j\to\infty}\lim_{t\to\pm\infty}
 \chi(x/|t|^\alpha)P_j S(-t)u(t)\quad\text{in }L^2.
\end{equation}
A single time-dependent, sufficiently slowly exhausting annular cutoff gives the same strong limit. No assumption on the spatial localization of the complementary state is made.
\end{theorem}

\subsection{The projected Cook estimate}
Put $h(t)=-g_2(|u(t)|^2)u(t)$, so that $i\partial_t u=H_0u+h$. Since $g_2(\rho)\le C\rho$ for all $\rho\ge0$, we have $|h|\le C|u|^3$. The uniform $H^1$ bound and two-dimensional Sobolev embeddings imply
\begin{equation}\label{sc:source}
 \sup_t\bigl(\norm{h(t)}_1+\norm{h(t)}_2\bigr)<\infty.
\end{equation}
In addition, the radial Sobolev inequality gives $|u(t,r)|\le Cr^{-1/2}$ uniformly in $t$. Consequently, for $R\ge1$,
\begin{equation}\label{sc:tail}
 \norm{\mathbf1_{r>R} h(t)}_1
 \le C\sup_{r>R}|u(t,r)|\norm{u(t)}_2^2
 \le CR^{-1/2}.
\end{equation}
This extra factor from the exterior source is crucial. The ordinary two-dimensional dispersive decay alone is not integrable.

\begin{lemma}[Integrable positive-energy Cook term]\label{lem:2dcook}
Under the hypotheses of Theorem~\ref{thm:2dscattering}, for every fixed $P$ and $0<\alpha<1/2$,
\begin{equation}\label{sc:cook}
 \int_1^\infty\norm{J_0(t)S(-t)P h(t)}_2\,dt<\infty.
\end{equation}
The constants in the estimate may depend on the fixed annular multiplier, and no uniformity as $\delta\downarrow0$ is asserted.
\end{lemma}
\begin{proof}
Split the nonlinear source into an interior and an exterior part at radius $\delta t/2$:
\[
 h_{\rm in}(t)=\mathbf1_{|x|\le\delta t/2}h(t),\qquad
 h_{\rm out}(t)=h(t)-h_{\rm in}(t).
\]
The kernel of $S(-t)P=e^{itp^2}\varphi(p)$ is
\[
 K_P(t,x,y)=(2\pi)^{-2}\int_{\R^2}
 e^{i((x-y)\cdot\xi+t|\xi|^2)}\varphi(\xi)\,d\xi.
\]
On the support of $J_0(t)$ and $h_{\rm in}(t)$, for all sufficiently large $t$, $|x-y|\le\delta t$. Writing the phase as $t\Phi$ with $\Phi=|\xi|^2+(x-y)\cdot\xi/t$, one has
\[
 |\grad_\xi\Phi|=|2\xi+(x-y)/t|\ge\delta
 \quad\text{on }\operatorname{supp}\varphi.
\]
Repeated integration by parts with the nonstationary-phase vector field
$\grad_\xi\Phi\cdot\grad_\xi/(it|\grad_\xi\Phi|^2)$ gives $|K_P|\le C_{N,P}t^{-N}$ there, for every integer $N\ge1$. The estimates are uniform over the indicated $x,y$ because $(x-y)/t$ stays in a compact set and the gradient is bounded away from zero. By \eqref{sc:source} and the area of the support of $J_0(t)$,
\begin{equation}\label{sc:in}
 \norm{J_0(t)S(-t)P h_{\rm in}(t)}_2
 \le C_{N,P}t^{\alpha-N}.
\end{equation}

For the exterior source we use the ordinary dispersive estimate. The multiplier $P$ is convolution with a Schwartz kernel, so it is bounded on $L^1$. Hence
\[
 \norm{S(-t)P h_{\rm out}(t)}_\infty
 \le C_P t^{-1}\norm{h_{\rm out}(t)}_1
 \le C_{P,\delta}t^{-3/2},
\]
by \eqref{sc:tail}. Localizing the output to a disk of radius $2t^\alpha$ gives
\begin{equation}\label{sc:out}
 \norm{J_0(t)S(-t)P h_{\rm out}(t)}_2
 \le C_{P,\delta}t^{-3/2+\alpha}.
\end{equation}
Since $\alpha<1/2$, the last expression is integrable at infinity, and \eqref{sc:in} is integrable for $N>1+\alpha$. On compact time intervals the estimate follows from \eqref{sc:source} and the $L^2$ operator bounds. This proves \eqref{sc:cook}.
\end{proof}

\subsection{Strong limit on a fixed energy band}
Set $w(t)=S(-t)u(t)$. In $L^2$, Duhamel's formula gives
\[
 w(T)-w(t)=-i\int_t^T S(-s)h(s)\,ds.
\]
The family $J_0(t)$ is pointwise nondecreasing in $t$ and converges strongly to the identity. In particular, for $s\ge t$ and any $v\in L^2$, $\norm{J_0(t)v}_2\le\norm{J_0(s)v}_2$. Therefore
\begin{align}
 \norm{J_0(t)P(w(T)-w(t))}_2
 &\le\int_t^T\norm{J_0(t)S(-s)P h(s)}_2\,ds\notag\\
 &\le\int_t^T\norm{J_0(s)S(-s)P h(s)}_2\,ds.\label{sc:cauchy}
\end{align}
This estimate is the reason an $L^1$ bound on $\partial_tJ_0$ is not needed. Indeed, $\norm{\partial_tJ_0(t)}$ has the borderline order $t^{-1}$, but monotonicity allows us to freeze the cutoff at the earlier time.

By the uniform $H^1$ bound, choose a sequence $T_n\to\infty$ such that $w(T_n)\rightharpoonup f$ in $H^1$. Fix $t$, take $T=T_n$ in \eqref{sc:cauchy}, and use weak lower semicontinuity. We obtain
\begin{equation}\label{sc:err}
 \norm{J_0(t)(P f-P w(t))}_2
 \le\int_t^\infty\norm{J_0(s)S(-s)P h(s)}_2\,ds\longrightarrow0.
\end{equation}
Since $J_0(t)P f\to P f$ strongly, this proves \eqref{sc:strong} at positive infinity. In particular, for fixed $P$, the local channel limit is independent of the initial choice of weakly convergent subsequence.

\subsection{Removal of the energy cutoff and uniqueness}
Any other weak cluster point $\widetilde f$ of $w(t)$ must satisfy $P\widetilde f=P f$ for every fixed annular multiplier $P$. To see this, note that
\[
 \ip{\phi}{(I-J_0(t))P w(t)}\longrightarrow0
 \qquad(\phi\in L^2),
\]
by the uniform $L^2$ bound and strong convergence of $J_0(t)$ on the test function. Thus the strong local limit in \eqref{sc:strong} also determines the weak limit of $P w(t)$.

Exhaust the spectrum by choosing $P_j=\varphi_j(p)$, $0\le\varphi_j\le1$, equal to one on $1/j\le|p|\le j$, and supported away from zero and infinity. Then $P_j\to I$ strongly in $L^2$ and $H^1$: the single point $p=0$ has zero Lebesgue measure. It follows that $\widetilde f=f$. Uniqueness of all weak cluster points and weak sequential compactness imply $w(t)\rightharpoonup f$ in $H^1$ as $t\to\infty$. Denote this unique limit by $f_+$.

The strong iterated limit \eqref{sc:iterated} now follows from $P_j f_+\to f_+$. To obtain a single channel extraction, choose increasing times $T_j\to\infty$ so that for all $t\ge T_j$ the right side of \eqref{sc:err} with $P=P_j$ is at most $1/j$. Let $j(t)$ be the largest $j$ with $T_j\le t$. Then
\begin{align*}
 \norm{J_0(t)P_{j(t)}w(t)-f_+}_2
 &\le 1/j(t)+\norm{(P_{j(t)}-I)f_+}_2
       +\norm{(J_0(t)-I)f_+}_2\longrightarrow0.
\end{align*}
This construction does not require bounds uniform in the energy cutoffs. It is even possible to choose the exhaustion times using the constants in the Cook bound and the a priori $H^1$ bound. Finally, $S(t)xS(-t)=x-2tp$, so the unitary conjugation of $J_0(t)$ is the physical channel observable in \eqref{sc:physical}. Applying the same argument to $\overline{u(-t)}$ proves the corresponding statements at negative infinity. This completes the proof of Theorem~\ref{thm:2dscattering}.\hfill$\square$

\begin{remark}[Order of limits and vanishing frequency]
The proof does not assert a strong limit of the uncut observable $J_0(t)w(t)$. A nonzero mass may remain in momentum regions whose width tends to zero with time. Such mass cannot be represented by an additional $L^2$ free scattering state concentrated at $p=0$, but it need not vanish as a part of the nonlinear solution. Keeping the fixed energy cutoff until after the time limit is precisely what avoids this issue. The free state itself is fully determined by its restrictions to the fixed annular bands.
\end{remark}

\subsection{Mass, kinetic energy and nonlinear energy decoupling}\label{sec:2denergy}
Let $f=f_\pm$ be the scattering state and define the exact complementary component
\begin{equation}\label{sc:W}
 W(t)=u(t)-S(t)f.
\end{equation}
Then $S(-t)W(t)\rightharpoonup0$ in $H^1$ at the corresponding infinity. In particular, the cross terms with $f$ in the $L^2$ and gradient inner products tend to zero. We obtain
\begin{align}
 M(u)&=M(f)+M(W(t))+o(1),\label{sc:massdec}\\
 \norm{\grad u(t)}_2^2&=\norm{\grad f}_2^2+\norm{\grad W(t)}_2^2+o(1).\label{sc:kindec}
\end{align}
For the nonlinear potential energy, first note that $\norm{S(t)f}_4\to0$. This follows by approximation of $f$ in $H^1$ by Schwartz data, the free dispersive estimate and interpolation for those data, and the uniform $H^1\to L^4$ bound for the error. Both $u$ and $W$ are uniformly bounded in $L^4$. Since $g_2(\rho)\le C\rho$, the mean value inequality gives
\[
 |G_2(|z|^2)-G_2(|z'|^2)|
 \le C(|z|^3+|z'|^3)|z-z'|.
\]
Using H\"older's inequality with $z=u$, $z'=W$, we get
\[
 \left|\int \bigl(G_2(|u|^2)-G_2(|W|^2)\bigr)\,dx\right|
 \le C(\norm{u}_4^3+\norm{W}_4^3)\norm{S(t)f}_4=o(1).
\]
Together with \eqref{sc:kindec}, conservation yields the energy identity
\begin{equation}\label{sc:energydec}
 \boxed{\lim_{t\to\pm\infty}E(W(t))
 =E(u)-\tfrac12\norm{\grad f_\pm}_2^2.}
\end{equation}
Likewise, the limiting mass of $W$ is $M(u)-M(f_\pm)$. These limits are independent of any scaling chosen to describe $W(t)$. They are consequences of the free-channel construction, without invoking a general theorem on physical localization of $W$.

\section{Exclusion of non-free ballistic spreading}\label{sec:ballistic}
We now address the separate propagation problem left open by the free-channel theorem. The argument is adapted from Soffer--Stewart--Wu, \emph{Long-range scattering} \cite{SofferStewartWu2026}, which to our knowledge is the only work containing the argument for the region $|x|>ct$, $c>0$. We follow especially Proposition~4.1 and Sections~4--5: first control the exterior radial momentum, then infer spatial localization using a truncated first moment. Their theorem concerns three-dimensional linear dynamics with a time-dependent potential satisfying spatial symbol estimates, and uses Dollard comparison dynamics. Those potential derivative assumptions are not automatic for our nonlinear equation at $H^1$ regularity. The following adaptation uses radial symmetry and the one-dimensional free Strichartz estimate instead. It does not require an auxiliary positive potential, estimates at zero energy, or higher derivatives of the nonlinear potential.

\begin{theorem}[Sub-ballistic localization of the complementary channel in two dimensions]\label{thm:2dballistic}
Under the hypotheses of Theorem~\ref{thm:2dscattering}, let $f_\pm$ be its free states and $W(t)=u(t)-S(t)f_\pm$ at the corresponding time infinity. Then for every fixed $\eta>0$,
\begin{equation}\label{sc:noballistic}
 \lim_{t\to\pm\infty}\norm{\mathbf1_{|x|>\eta |t|}W(t)}_2=0.
\end{equation}
In particular every radial $H^1$ solution has a unique free channel plus a complementary state with sub-ballistic spatial spreading, with the limiting mass and energy in \eqref{sc:massdec} and \eqref{sc:energydec}. The statement concerns localization in $L^2$; it does not assert sub-ballistic localization of the gradient, or a fixed polynomial localization rate for the complementary state.
\end{theorem}

\subsection{Radial reduction and the exterior radial momentum}
It suffices to work at positive infinity. Write $g=g_2$ for the two-dimensional nonlinear coefficient. We use only
\begin{equation}\label{bal:g}
 |g(\rho)|\le C\rho,\qquad |g'(\rho)|\le C,\qquad
 |\rho g(\rho)-G_2(\rho)|\le C\rho^2.
\end{equation}
All three bounds hold for \eqref{2dnls} for any $c,\varepsilon,\sigma>0$; the last follows by integration from the first. Constants below may depend on the uniform energy bound and the nonlinearity.

Let $\mathcal T$ be the isometry from radial $L^2(\R^2)$ to $L^2(\R)$ functions supported on the positive half-line, defined by $(\mathcal T h)(r)=\sqrt{2\pi r}\,h(r)$ for $r>0$, and zero for $r\le0$. Fix a smooth real cutoff $\zeta(r)$ equal to zero for $r\le1$ and to one for $r\ge2$. Then
\[
 v(t,r)=\zeta(r)(\mathcal T u(t))(r),\qquad
 \sup_t\norm{v(t)}_{H^1(\R)}<\infty.
\]
Indeed, the derivative of $\sqrt r$ contributes a bounded coefficient on the support of $\zeta$. In the exterior $r>2$, the equation becomes
\begin{equation}\label{bal:radial}
 i\partial_t v=D^2v+V(t,r)v,\qquad D=-i\partial_r,\qquad
 V(t,r)=-\frac{1}{4r^2}-g\!\left(\frac{|v(t,r)|^2}{2\pi r}\right).
\end{equation}
The inverse-square term is the radial Laplacian correction. On the whole line this equation holds with a smooth-in-$r$ extension of the geometric coefficient away from the origin and an additional source supported in the fixed cutoff region. All operators below vanish there for sufficiently large $t$. We use the same notation for the case of a radial free solution, in which $g=0$.

Fix $3/4<\alpha<1$ and choose a smooth nondecreasing $F$ on the real line, zero for $r\le1$, one for $r\ge2$, with $0\le F\le1$. Define
\begin{equation}\label{bal:B}
 F_\alpha(t,r)=F(r/t^\alpha),\quad b(t,r)=F_\alpha(t,r)^2,\quad
 B(t)=F_\alpha D F_\alpha=\tfrac12(bD+Db).
\end{equation}
The operator $B$ corresponds to the localized radial momentum in physical coordinates: $\mathcal T^{-1}D\mathcal T=-i(\partial_r+1/(2r))$ on exterior radial functions. In particular, $B$ is uniformly bounded from $H^1(\R)$ to $L^2(\R)$.

\begin{lemma}[Exterior radial smoothing]\label{lem:bal-smoothing}
For the function $v$ above, and also for the radial reduction of a uniformly $H^1$-bounded radial free wave,
\begin{equation}\label{bal:smooth}
 \int_{t_0}^{\infty}\int_{\R} b_r(t,r)|\partial_r v(t,r)|^2\,dr\,dt<\infty
\end{equation}
for sufficiently large fixed $t_0$. For the one-dimensional free solution $z(t)=e^{-itD^2}\phi$, the same bound holds, with the left side bounded by $C\norm{\phi}_{H^1}^2$.
\end{lemma}
\begin{proof}
The one-dimensional commutator identity is
\begin{equation}\label{bal:comm}
 i[D^2,B]=2D b_r D-\tfrac12 b_{rrr},\qquad
 i[V,B]=-bV_r.
\end{equation}
Hence, in the sense of quadratic forms,
\begin{equation}\label{bal:virial}
 \frac{d}{dt}\ip{v}{Bv}=2\int b_r|v_r|^2-\tfrac12\int b_{rrr}|v|^2
 +\operatorname{Re}\int b_t\overline v Dv-\int bV_r|v|^2.
\end{equation}
Here and below integrals in $r$ are over the real line unless otherwise indicated. The compact cutoff source in \eqref{bal:radial} contributes zero. The formula can be justified by regularizing the localized first-order multiplier and approximating in $H^1$ on compact time intervals. Only first derivatives of $v$ occur in the resulting forms. The same justification applies to the mixed identities below.

The geometric potential contributes $O(t^{-3\alpha})$ in \eqref{bal:virial}. For the nonlinear term, set $\rho=|v|^2/(2\pi r)$ on the support of $b$. Integration by parts gives
\begin{align}
 \int b |v|^2 g'(\rho)\rho_r\,dr
 &=2\pi\int br\,\partial_r\{\rho g(\rho)-G_2(\rho)\}\,dr\notag\\
 &=-2\pi\int (b+rb_r)\{\rho g(\rho)-G_2(\rho)\}\,dr.\label{bal:nonlincomm}
\end{align}
The boundary term vanishes (or one first uses a large-radius cutoff and then takes the limit). By \eqref{bal:g}, boundedness of $b+rb_r$, and the one-dimensional $H^1$ bound, the last expression is bounded in absolute value by $C t^{-2\alpha}\norm{v}_4^4\le C t^{-2\alpha}$. This is the key improvement over a pointwise estimate on $V_r$.

On the transition shell $t^\alpha\le r\le2t^\alpha$,
\[
 b_t=-\frac{\alpha r}{t}b_r,\qquad
 |b_t|\le C t^{\alpha-1}b_r,
 \qquad \norm{b_r}_\infty\lesssim t^{-\alpha}.
\]
Cauchy--Schwarz and Young's inequality give
\[
 \left|\operatorname{Re}\int b_t\overline v Dv\right|
 \le \int b_r|v_r|^2+C t^{\alpha-2}\norm{v}_2^2.
\]
Since $\norm{b_{rrr}}_\infty\lesssim t^{-3\alpha}$, all error terms are integrable. Integrating the lower bound for \eqref{bal:virial} and using boundedness of $\ip{v}{Bv}$ proves \eqref{bal:smooth}. For $z=e^{-itD^2}\phi$ the same computation with $V=0$ and no cutoff source gives the uniform estimate in terms of $\norm{\phi}_{H^1}$. The radial free case follows from the computation with only the geometric potential.
\end{proof}

\subsection{A strong exterior momentum limit in a negative Sobolev space}
The auxiliary wave operator in Proposition~4.1 of \cite{SofferStewartWu2026} is used to pair a strongly convergent exterior observable with a weakly convergent interaction-picture state. Here it is enough to prove the strong limit in $H^{-1}$, since the other factor is uniformly bounded in $H^1$.

\begin{lemma}[Exterior momentum channel]\label{lem:bal-channel}
For $v$ as in Lemma~\ref{lem:bal-smoothing}, there is $\ell_v\in H^{-1}(\R)$ such that
\begin{equation}\label{bal:strong}
 e^{itD^2}B(t)v(t)\longrightarrow\ell_v
 \quad\text{strongly in }H^{-1}(\R).
\end{equation}
\end{lemma}
\begin{proof}
The Duhamel derivative on the exterior is
\[
 \partial_t(e^{itD^2}Bv)=e^{itD^2}\bigl((\partial_t B+i[D^2,B])v-iB(Vv)\bigr).
\]
The derivative of the nonlinear source can be estimated without high regularity. On $r\ge t^\alpha$ one has, by \eqref{bal:g},
\[
 |\partial_r(g(\rho)v)|\lesssim r^{-1}|v|^2|v_r|+r^{-2}|v|^3.
\]
Since $v$ is uniformly bounded in $H^1(\R)$, the right side has exterior $L^1(dr)$ norm $O(t^{-\alpha})$. The derivative of $r^{-2}v$ is bounded in exterior $L^1$ by $C(t^{-3\alpha/2}+t^{-5\alpha/2})$, by Cauchy--Schwarz. The zeroth-order terms in $B(Vv)$, arising from $b_r$, have the same or faster decay. Consequently,
\begin{equation}\label{bal:source}
 \norm{B(t)(V(t)v(t))}_{L^1(\R)}\lesssim t^{-\alpha}.
\end{equation}
Because $4\alpha/3>1$, the source belongs to $L_t^{4/3}L_r^1$. The dual one-dimensional free Strichartz estimate for the admissible pair $(4,\infty)$ (see, e.g., \cite{Tao2006}) gives
\[
 \left\|\int_{T_1}^{T_2}e^{itD^2}B(Vv)\,dt\right\|_2
 \lesssim \norm{B(Vv)}_{L_t^{4/3}([T_1,T_2];L_r^1)}=o_{T_1\to\infty}(1),
\]
uniformly for $T_2\ge T_1$. In particular this term converges in $H^{-1}$.

For the kinetic contribution, test against $\phi\in H^1(\R)$ and let $z(t)=e^{-itD^2}\phi$. The leading commutator is estimated by
\begin{align*}
 \left|\int_{T_1}^{T_2}\ip{z(t)}{2D b_r Dv(t)}\,dt\right|
 &\le 2\left(\int_{T_1}^{T_2}\int b_r|z_r|^2\right)^{1/2}
 \left(\int_{T_1}^{T_2}\int b_r|v_r|^2\right)^{1/2}\\
 &\le C\norm{\phi}_{H^1}
 \left(\int_{T_1}^{\infty}\int b_r|v_r|^2\right)^{1/2}.
\end{align*}
This tends to zero uniformly on the unit ball of $H^1$, by Lemma~\ref{lem:bal-smoothing}. The $b_{rrr}$ term is absolutely integrable as an $L^2$ multiplier.

Finally, $\partial_t B=b_t D-i b_{tr}/2$. The contribution of $b_{tr}$ is integrable since its supremum is $O(t^{-1-\alpha})$. For $b_tD$, the corresponding mixed estimate is
\[
 \int_{T_1}^{T_2}|\ip{z}{b_t Dv}|\,dt
 \lesssim \left(\int_{T_1}^{\infty}\int b_r|v_r|^2\right)^{1/2}
 \left(\int_{T_1}^{\infty}t^{2\alpha-2}\int b_r|z|^2\right)^{1/2}.
\]
The second factor is at most $C\norm{\phi}_2(\int_{T_1}^{\infty}t^{\alpha-2}\,dt)^{1/2}$. This is finite because $\alpha<1$. All terms are thus Cauchy in $H^{-1}$, proving \eqref{bal:strong}. This is a vector limit for the given trajectory, not an assertion of a bounded operator on the full nonlinear phase space.
\end{proof}

\subsection{Passage from the two-dimensional free state to radial free motion}
Let $f=f_+$ and $w=u-S(t)f$, so $S(-t)w(t)\rightharpoonup0$ in $H^1(\R^2)$ by Theorem~\ref{thm:2dscattering}. The radiality of $f$ follows from weak convergence. We claim
\begin{equation}\label{bal:weak1}
 e^{itD^2}v_w(t)\rightharpoonup0\quad\text{in }H^1(\R),\qquad v_w=\zeta \mathcal T w.
\end{equation}
To check the different free comparison dynamics, use the unitary Fourier convention in both dimensions. The standard free factorization (obtained by completing the square in the free kernel) in dimension $n$ is
\[
 e^{it\Delta_n}h(x)=(2it)^{-n/2}e^{i|x|^2/(4t)}\,
 \widehat{e^{i|\cdot|^2/(4t)}h}(x/(2t)).
\]
Replacing the Fourier transform on the right by $\widehat h$ gives an $o_{L^2}(1)$ error as $t\to+\infty$, by dominated convergence and Plancherel. For radial $h\in L^2(\R^2)$ define $a_h\in L^2(\R)$ by
\[
 \widehat a_h(k)=\begin{cases}e^{-i\pi/4}\sqrt{2\pi k}\,\widehat h(k),&k>0,\\0,&k\le0.\end{cases}
\]
Here $\widehat h(k)$ is its radial Fourier transform evaluated at radius $k$. The map is unitary onto the positive-frequency subspace of $L^2(\R)$. The two free factorizations yield
\begin{equation}\label{bal:freeident}
 \norm{\mathcal T S(t)h-e^{-itD^2}a_h}_{L^2(\R)}\longrightarrow0.
\end{equation}
For the negative-frequency subspace, the same free factorization gives $\norm{\mathbf1_{r>0}e^{-itD^2}a}_2\to0$. In addition, each fixed free test has vanishing mass in the fixed region $0<r<2$. Thus tests against positive-frequency $a_h$ in $\ip{e^{-itD^2}a_h}{\zeta \mathcal T w(t)}$ reduce, up to $o(1)$, to tests against $S(t)h$ in two dimensions; tests against negative frequencies vanish. This proves weak $L^2$ convergence in \eqref{bal:weak1}. Uniform $H^1$ boundedness of $v_w$ then upgrades it to weak $H^1$ convergence.

Apply Lemma~\ref{lem:bal-channel} separately to $u$ and to $S(t)f$. Their difference satisfies $e^{itD^2}Bv_w\to\ell$ strongly in $H^{-1}$. Pair this convergence with \eqref{bal:weak1}, using the $H^1,H^{-1}$ duality (which agrees with the $L^2$ inner product for these vectors). We conclude
\begin{equation}\label{bal:fluxzero}
 \boxed{\ip{v_w(t)}{B(t)v_w(t)}
 =\int b(t,r)\operatorname{Im}(\overline{v_w}\partial_r v_w)\,dr\longrightarrow0.}
\end{equation}
Moreover, by Lemma~\ref{lem:bal-smoothing} and the triangle inequality in the weighted spacetime norm,
\begin{equation}\label{bal:wsmooth}
 \int_{t_0}^{\infty}\int b_r|\partial_r v_w|^2<\infty.
\end{equation}
This proves the exterior radial momentum assertion without treating the complementary state as an exact nonlinear solution.

\subsection{Truncated first moment and exclusion of ballistic mass}
We give a variant of the truncated first-moment argument from Section~5 of \cite{SofferStewartWu2026}. The uniform $H^1$ bound also supplies an elementary large-velocity tail estimate. This avoids requiring a first moment of the initial data or uniform-in-truncation commutator estimates at the distant boundary.

Choose a smooth nondecreasing $G_*(s)$ on $s\ge0$ equal to $s$ for $s\le1$ and constant for $s\ge2$, with bounded derivative. Write $G_R(r)=R G_*(r/R)$; this notation is unrelated to the nonlinear primitive $G_2$. In particular $G_R(r)\le C\min(r,R)$ and $G_R(r)\ge\min(r,R)$, while $G_R'=1$ for $r\le R$. Set
\[
 I_R(t)=\int_{\R^2} b(t,|x|)G_R(|x|)|w(t,x)|^2\,dx.
\]
For large fixed $t_0$ the support of the multiplier is in $r>2$. The local mass identity for $w$, whose equation is $iw_t=-\Delta w-g(|u|^2)u$, yields
\begin{align}
 I_R'(t)={}&\int b_tG_R|v_w|^2\,dr
 +2\int b_rG_R\,\operatorname{Im}(\overline{v_w}v_{w,r})\,dr\notag\\
 &+2\int bG_R'\,\operatorname{Im}(\overline{v_w}v_{w,r})\,dr+\mathcal E_R(t),\label{bal:moment}
\end{align}
where the last term is the nonlinear source contribution. In particular it is not omitted merely because $w$ is orthogonal to free waves.

First, the term with $b_t$ integrates to $O(T^\alpha)$ on $[t_0,T]$ since $G_R(r)\le Cr$ and $b_t$ is supported on the shell. Next, by \eqref{bal:wsmooth},
\begin{align*}
 \int_{t_0}^T\left|\int b_rG_R\,\operatorname{Im}(\overline{v_w}v_{w,r})\,dr\right|dt
 &\le \left(\int_{t_0}^T\int b_r|v_{w,r}|^2\right)^{1/2}
 \left(\int_{t_0}^T\int b_rG_R^2|v_w|^2\right)^{1/2}\\
 &\lesssim T^{(1+\alpha)/2}=o(T).
\end{align*}
Both bounds are independent of $R$.

For the source in \eqref{bal:moment}, the real part of $\bar w u$ contributed by $|u|^2$ has zero imaginary part. With $z_2(t)=S(t)f$, it follows that
\begin{equation}\label{bal:sourceerror}
 |\mathcal E_R(t)|\le C\int_{\R^2}r\,g(|u|^2)|u|\,|z_2|\,dx=o(1),
\end{equation}
uniformly in $R$. Here is a direct proof of the last assertion. The radial lemma gives $\sup_{r>0}r|u(t,r)|^2\le C$, hence $\norm{r g(|u|^2)u}_2\le C$. Approximate $f$ in $L^2$ by radial Schwartz data $h$ with smooth compact Fourier support. The approximation error in \eqref{bal:sourceerror} is bounded by $C\norm{f-h}_2$ for all $t$. For the approximating free wave, the ordinary two-dimensional dispersive bound for $r\le Ct$ and nonstationary phase for $r>Ct$ (with $C$ larger than twice the Fourier support radius) show that $\norm{\mathcal T S(t)h}_\infty\to0$. Writing the integral in radial coordinates gives
\[
 \int r\,g(|u|^2)|u|\,|S(t)h|\,dx
 \lesssim \int_0^\infty |\mathcal T u|^3 |\mathcal T S(t)h|\,dr
 \lesssim \norm{\mathcal T u}_\infty\norm{\mathcal T u}_2^2\norm{\mathcal T S(t)h}_\infty\to0.
\]
The radial lemma and the $H^1$ bound control $\norm{\mathcal T u}_\infty$ uniformly, including near the origin. Then let $h\to f$ to prove \eqref{bal:sourceerror}. Its time integral is $o(T)$.

It remains to handle the truncation in the leading flux of \eqref{bal:moment}. For $y=u$ and $y=z_2$, apply the ordinary local mass identity to a cutoff equal to zero on $r\le R/2$ and one on $r\ge R$. Because each solves an equation with a real multiplication potential and has uniformly bounded $H^1$ norm, the derivative is bounded in absolute value by $C/R$. Thus for $t_0\le t\le T$,
\begin{equation}\label{bal:maxvel}
 \int_{r>R}|w(t)|^2\,dx
 \le 2\int_{r>R/2}(|u(t_0)|^2+|z_2(t_0)|^2)\,dx+C T/R.
\end{equation}
In particular for $R=KT$, with $K\ge1$ fixed, this is at most $o_{T\to\infty}(1)+C/K$, uniformly for $t\in[t_0,T]$. Since $G_R'=1$ on $r\le R$, the difference between the leading flux in \eqref{bal:moment} and $2\ip{v_w}{Bv_w}$ is bounded by
\[
 C\norm{\mathbf1_{r>R}v_w}_2\norm{\partial_r v_w}_2
 \le o_{T\to\infty}(1)+C K^{-1/2}.
\]
By \eqref{bal:fluxzero}, the time average of $\ip{v_w}{Bv_w}$ tends to zero. Combining the preceding bounds yields
\[
 \limsup_{T\to\infty}\frac{I_{KT}(T)}{T}\le C K^{-1/2}.
\]
Here $I_{KT}(t_0)/T\to0$ for fixed $K$: the multiplier $G_R/R$ is bounded and tends pointwise to zero, so dominated convergence applies to the initial $L^2$ data. No moment assumption is used.

For any fixed $\eta>0$ and $K\ge\max(1,\eta)$, the cutoff $b(T,r)$ equals one for $r>\eta T$ once $T$ is large. On this region $G_{KT}(r)\ge\eta T$. Therefore
\[
 \limsup_{T\to\infty}\int_{r>\eta T}|w(T,x)|^2\,dx
 \le \frac{C}{\eta\sqrt K}.
\]
Sending $K\to\infty$ proves \eqref{sc:noballistic}. Time reversal proves the negative-time result and completes the proof of Theorem~\ref{thm:2dballistic}.

\subsection{Consequences and scope of completeness}
Theorems~\ref{thm:2dscattering} and \ref{thm:2dballistic}, together with \eqref{sc:massdec} and \eqref{sc:energydec}, give a decomposition of every radial $H^1$ solution in two dimensions into a free wave and a sub-ballistic state. The sub-ballistic state may contain both localized and weakly localized parts, which are not separated here. The free part itself has its usual ballistic velocity distribution, as follows from the free factorization used above; its mass in $r\le\eta |t|$ tends to $\int_{|p|\le\eta/2}|\widehat f_\pm(p)|^2\,dp$. Sending $\eta\downarrow0$ separates it from the complementary component. Thus no non-free component of positive mass can spread ballistically. The proof is not a soliton resolution theorem, does not assert an autonomous equation for $W$, and does not classify the low-frequency channels. The stronger power-law localization established in Section~\ref{sec:twoD} remains specific to the constructed solution.

\begin{remark}[Negative energy]\label{rem:neg}
Let $u$ be a radial $H^1$ solution of \eqref{2dnls} with $E(u)<0$. Its non-free part $W$ is nonzero, and a part of its mass stays in a fixed ball: there is $R$ such that $\liminf_{t\to\pm\infty}\int_{|x|\le R}|W(t)|^2\,dx>0$. Indeed, \eqref{sc:energydec} gives $\lim E(W(t))\le E(u)<0$, hence $\liminf\int G_2(|W(t)|^2)\,dx\ge2|E(u)|$. If the claim failed, there would be a sequence of times along which the mass of $W$ in every fixed ball tends to zero, and radial compactness would give $W\to0$ in $L^4$ along it, a contradiction. Thus for an open set of radial data the solution has a nonzero non-free part which does not spread completely. Whether it also has a weakly localized part is the question discussed in Remarks~\ref{rem:mass} and~\ref{rem:2d}.
\end{remark}

The comparison-potential idea remains a possible route to more refined nonradial or low-energy results; see the regular-threshold weighted estimates of Erdo{\u g}an and Green \cite{ErdoganGreen2013}. For the present radial ballistic conclusion it is unnecessary. The crucial new inputs in dimension two are the radial conjugation to one dimension, the exterior nonlinear cancellation \eqref{bal:nonlincomm}, and the integrable dual Strichartz source \eqref{bal:source}. The use of the negative Sobolev topology in \eqref{bal:strong} is sufficient for the radial momentum pairing and avoids demanding an additional derivative of the energy-class solution.

\section{Application to the constructed two-dimensional spreading solution}\label{sec:2dapplication}
We now collect the conclusions for the solution of Section~\ref{sec:twoD}. Its free channel exists by Section~\ref{sec:2dscattering}, and the sub-ballistic localization of Section~\ref{sec:ballistic} applies to it. For this particular solution the mass flux bound \eqref{2dflux} gives a stronger polynomial localization estimate directly, without those general results.

\begin{theorem}[Nontrivial weakly localized asymptotic state in two dimensions]\label{thm:2dfinal}
For every $c,\varepsilon,\sigma>0$, the two-dimensional saturated equation \eqref{2dnls} has a global nonzero radial solution $U$ of critical mass $M_c$ and zero energy such that:
\begin{enumerate}
 \item Its free scattering channel at past infinity exists in the sense of Theorem~\ref{thm:2dscattering} and is zero: $f_-=0$.
 \item Its complementary state $W=U-S(t)f_-=U$ has limiting mass $M_c$ and energy zero. It is weakly localized along the sequence $t_n$ below, and for all times
 \begin{equation}\label{sc:weakloc}
 \lim_{t\to-\infty}\int_{|x|>|t|^\gamma}|U(t,x)|^2\,dx=0
 \qquad(3/4<\gamma<1).
 \end{equation}
 \item It is not uniformly spatially tight. Along a sequence $t_n\to-\infty$, there are scales $\lambda_n\to\infty$ and phases $\gamma_n$ such that \eqref{2dprofile} and \eqref{2dbounds} hold. Its characteristic spatial and momentum scales along that sequence are $\lambda_n$ and $\lambda_n^{-1}$, respectively.
\end{enumerate}
In particular this solution cannot consist asymptotically of a free wave plus a uniformly spatially tight state. Along the sequence $t_n$ its position and momentum scales are balanced in the sense of Remark~\ref{balanced}.
\end{theorem}
\begin{proof}
Take the solution $U$ of Theorem~\ref{thm:2d}. Its global uniform $H^1$ bound follows from conservation and the boundedness of the nonlinear potential, so Theorem~\ref{thm:2dscattering} applies. Let $t_n\to-\infty$ be the sequence from Section~\ref{sec:twoD} on which $k_n=\norm{\grad U(t_n)}_2\to0$. For each fixed $\eta>0$,
\[
 \norm{\mathbf1_{|p|>\eta}S(-t_n)U(t_n)}_2
 \le \eta^{-1}k_n\longrightarrow0.
\]
By the weak limit \eqref{sc:weak}, $\mathbf1_{|p|>\eta}f_-=0$. Letting $\eta\downarrow0$ proves $f_-=0$, since an $L^2$ function cannot be supported at a single momentum. Equivalently, this follows from \eqref{sc:kindec} along the same sequence. Equations \eqref{sc:massdec} and \eqref{sc:energydec} give the stated asymptotic mass and energy.

To prove the exterior bound, let $T\ge1$ and choose a smooth spatial cutoff $\theta_R$ equal to one on $|x|\le R/2$, zero on $|x|\ge R$, with $R=T^\gamma$. By \eqref{2dflux},
\[
 \int_{|x|>R}|U(-T)|^2\,dx
 \le \int(1-\theta_R)|U(0)|^2\,dx+C T^{3/4-\gamma}.
\]
The first term tends to zero by $U(0)\in L^2$, and the second because $\gamma>3/4$. This proves \eqref{sc:weakloc}, and in particular excludes ballistic mass for this trajectory. No general result on the complementary channel is used.

On the spreading sequence, the fixed-ball estimate \eqref{2dlocalmass} gives vanishing mass in every fixed spatial ball. With \eqref{sc:weakloc}, $U$ is weakly localized along $t_n$. This is in contradiction to uniform tightness and conservation of $M_c>0$. Moreover, by \eqref{2dprofile} and Plancherel, both the position and momentum distributions are concentrated at reciprocal scales: given any fixed small mass tolerance, suitable constant-factor annuli at radii $\lambda_n$ and $\lambda_n^{-1}$ retain all but that tolerance. The polynomial bounds \eqref{2dbounds} imply that a subsequence has a logarithmic exponent $a\in[a_2,3/4]\subset(0,1)$ with $\lambda_n=|t_n|^{a+o(1)}$. Thus its position and momentum exponents agree, in the sense of subsequential logarithmic scales. This proves the theorem.
\end{proof}

\paragraph{Final comments.} For the constructed trajectory, the vanishing of the free channel, the exterior bound for all times, and the balanced spreading along a sequence are established without asymptotic completeness. Asymptotic completeness in the form \eqref{acsplit} gives spreading for all times. The classification of the low-frequency phase-space channels, the sharp exponent $1/(2+\sigma)$, and the expectations in Sections~\ref{sec:expect} and~\ref{sec:expect2d} remain open.

\clearpage
\section*{Acknowledgements}
A.S. was partially supported by NSF-DMS 2205931 and Simons Foundations 395767.

\end{document}